\documentclass[11pt,a4paper]{amsart}
\usepackage[T1]{fontenc}
\usepackage{lmodern}
\usepackage{microtype}
\usepackage[margin=29mm,headheight=14pt]{geometry}
\usepackage{amsmath,amssymb,amsthm,mathtools}
\usepackage{bm}
\usepackage{extpfeil}
\usepackage{mathdots}
\usepackage{enumitem}
\usepackage[hidelinks]{hyperref}
\usepackage{tikz-cd}
\hypersetup{pdftitle={Massey products with restricted ramification over number fields},
  pdfsubject={Research draft: an independent cohomological proof},
  pdfkeywords={Massey products, number fields, Galois cohomology, Poitou--Tate duality}}
\usepackage{tikz}
\usetikzlibrary{matrix,positioning,calc,decorations.pathreplacing}
\usepackage{orcidlink}
 \usepackage{xcolor}
\numberwithin{equation}{section}
\newtheorem{theorem}{Theorem}[section]
\newtheorem{conjecture}[theorem]{Conjecture}
\newtheorem{proposition}[theorem]{Proposition}
\newtheorem{lemma}[theorem]{Lemma}
\newtheorem{corollary}[theorem]{Corollary}
\theoremstyle{definition}
\newtheorem{definition}[theorem]{Definition}
\newtheorem{property}[theorem]{Property}
\theoremstyle{remark}
\newtheorem{remark}[theorem]{Remark}
\newcommand{\F}{\mathbb{F}}
\newcommand{\Fp}{\mathbb{F}_p}
\newcommand{\GK}{G_K}
\newcommand{\Sha}{\operatorname{Sha}}
\newcommand{\im}{\operatorname{im}}
\newcommand{\Hom}{\operatorname{Hom}}
\newcommand{\Gal}{\operatorname{Gal}}
\newcommand{\Frob}{\operatorname{Frob}}

\newcommand{\hc}{H^1_{\mathrm{loc}}}
\newcommand{\un}{\mathrm U}

\newcommand{\ang}[1]{\langle #1\rangle}
\newcommand{\loc}{\operatorname{loc}}

\newcommand{\eps}{\varepsilon}

\setlist[enumerate]{label=\textup{(\roman*)},leftmargin=*,itemsep=3pt}
\title{Massey products with restricted ramification over number fields}
\date{\today}
\author{Peikai Qi\,\orcidlink{0009-0004-4319-4359}}
\email{qipeikai@amss.ac.cn}
\address{Morningside Center of Mathematics, Chinese Academy of Science, Beijing}

\begin{document}
\begin{abstract}
We introduce a new cohomological method for eliminating 
local-global obstructions in unipotent Galois embedding problems, 
which yields uniform control of ramification in Massey vanishing.

For a number field \(K\) containing the \(p\)-th roots of unity,
 we establish a criterion on a set of primes \(S\) such that the cochain algebra $\mathcal{C}^\cdot (G_{K,S},\F_p)$
  satisfies the Massey vanishing property. 
  In particular, Massey products vanishing property holds
   whenever the Dirichlet density of \(S\) exceeds \(1-(p-1)/p^2\). 
 We also constructed a special set of primes $S$ 
of density zero such that the Massey vanishing property holds for $G_{K,S}$.

Our approach also yields a new proof of the Massey vanishing theorem for number fields due to Harpaz and Wittenberg.
\end{abstract}
\maketitle

\section{Introduction}

Let $K$ be a number field and $p$ a prime, and give $\F_p$ the
trivial action of its absolute Galois group $\GK$.
For $\chi_1,\ldots,\chi_n\in H^1(K,\F_p)$, the $n$-fold Massey product
is a possibly empty subset of $H^2(K,\F_p)$.  We prove the following
known theorem by a direct cohomological construction that does not use
its existing proof.

\begin{theorem}\label{thm:main}
Let $K$ be a number field, $p$ any prime, and $n\geq3$.  For all
$\chi_i\in H^1(K,\F_p)$,
\[
\ang{\chi_1,\ldots,\chi_n}\ne\varnothing
\quad\Longrightarrow\quad
0\in\ang{\chi_1,\ldots,\chi_n}.
\]
\end{theorem}

Theorem~\ref{thm:main} is due to Harpaz and Wittenberg
\cite{HarpazWittenberg2023}.

\subsection*{Previous work on the Massey vanishing conjecture}

Assume for now that $K$ is a field of characteristic different from $p$
containing a primitive $p$th root of unity $\zeta_p$. Use $\zeta_p$ to
identify $\mu_p$ with $\Fp$. The norm residue theorem of Rost and
Voevodsky then gives an isomorphism of graded rings
\[
 K^M_*(K)/p \ \xrightarrow{\ \sim\ }\ H^*(G_K,\Fp).
\]
Thus $H^*(G_K,\Fp)$ is generated by the Kummer classes
$[u]\in H^1(G_K,\Fp)$, with defining relations
$[u]\cup[1-u]=0$ for $u\in K^\times\setminus\{1\}$
\cite{Voevodsky2011}. In degree two, the choice of $\zeta_p$ also
identifies $H^2(G_K,\Fp)$ with $\operatorname{Br}(K)[p]$.

The higher products introduced by Massey \cite{Massey1958} to study the structure
of the cohomology of topological spaces have been adapted to
 differential graded algebra.  If a differential graded algebra is
\emph{formal}, it is quasi-isomorphic to its cohomology algebra with
zero differential. If a differential graded algebra is formal,  every
defined higher Massey product then contains zero.

Min\'a\v c and T\^an formulated the following conjecture \cite{MinacTanGalois}.
\begin{conjecture}
\label{conj:massey-vanishing}
Let $K$ be a field containing a primitive $p$th root of unity.
For every $n\geq 3$ and all $\chi_1,\ldots,\chi_n\in H^1(G_K,\Fp)$,
the Massey product $\ang{\chi_1,\ldots,\chi_n}$ contains zero whenever
it is defined.
\end{conjecture}

This vanishing property is strictly weaker than formality. For local fields all Massey
products vanish, yet the cochain algebra is nonformal
\cite{MinacTanGalois,Positselski2017}. Merkurjev and Scavia constructed
nonformal examples at every prime, even over fields containing all roots
of unity \cite{MerkurjevScaviaNonformal}. In addition, 
Dwyer's interpretation explains how vanishing restricts the structure
of $G_K$ \cite{Dwyer1975}. Thus the triple vanishing theorem gives a
test for a profinite group to be an absolute Galois group. 

Conjecture~\ref{conj:massey-vanishing} remains open in general.
We recall some known cases in the following. 
\begin{enumerate}
\item \emph{Triple products.}
Hopkins and Wickelgren proved triple vanishing modulo $2$ for global
fields of characteristic different from $2$ \cite{HopkinsWickelgren2015}.
Min\'a\v c and T\^an extended this result to arbitrary fields
\cite{MinacTanGalois}.
For arbitrary $p$, Matzri proved triple vanishing when $\mu_p\subset K$
\cite{Matzri2014}. Efrat and Matzri gave another proof \cite{EfratMatzri2017}.
Min\'a\v c and T\^an proved it for every field \cite{MinacTanAllFields}.

\item \emph{Products with repeated entries.}
Suppose that $a\cup b=0$. If $a$ and $b$ are linearly independent,
Min\'a\v c and T\^an showed that for $1\leq k<p$ the products
$\ang{\underbrace{a,\ldots,a}_{k},b}$ and
$\ang{\underbrace{a,\ldots,a}_{k},b,a}$ and their reversals all
contain zero \cite[Theorem~5.9]{MinacTanAllFields}.
 Lam, Liu, Sharifi, Wake and Wang
deduced triple vanishing at odd primes from this $p$-fold vanishing
\cite[Theorem~C]{LamLiuSharifiWakeWang2023}.

\item \emph{Fourfold products.}
Guillot, Min\'a\v c and Topaz, with an appendix by Wittenberg, proved
fourfold vanishing modulo $2$ over number fields \cite{GuillotMinacTopaz2018}.
Merkurjev and Scavia proved it over arbitrary fields
\cite{MerkurjevScaviaDegenerate,MerkurjevScaviaFourfold}.
For groups satisfying formal Hilbert~90, they also proved triple vanishing
at every prime and vanishing of defined products $\ang{a,b,c,a}$ modulo $2$
\cite{MerkurjevScaviaHilbert}.

\item \emph{All lengths over special fields.}
Min\'a\v c and T\^an's theorem for Demushkin groups gives the local-field
case \cite[Theorem~4.3]{MinacTanGalois}. They also proved vanishing for
$p$-rigid fields at odd primes \cite{MinacTanRigid}. P\'al and Szab\'o
proved vanishing for fields of virtual cohomological dimension at most
one \cite{PalSzabo}, and P\'al and Quick proved mod-$2$ formality for
real projective groups \cite{PalQuickReal}. Quadrelli proved vanishing
for pro-$p$ groups of elementary type \cite{QuadrelliElementary}
\cite{QuadrelliPythagorean}.

\item \emph{All lengths over number fields.}
Harpaz and Wittenberg proved vanishing for every $p$ and every $n\geq3$
\cite[Theorem~5.1]{HarpazWittenberg2023}.

\item \emph{Restricted ramification.}
Hamza, Lim and Maire proved strong Massey vanishing for certain
pro-$p$ Galois groups of number fields with prescribed ramification
and splitting \cite{HamzaLimMaire2025}.
\end{enumerate}

\emph{Roots of unity and strong Massey vanishing.}
We prove  Theorem~\ref{thm:main} without assuming $\mu_p\in K$. The
distinction between $\mu_p\subset K$ and $\mu_p\not\subset K$ appears in the \emph{strong Massey vanishing property},
which asks whether
\[
 \chi_i\cup\chi_{i+1}=0\quad(1\leq i<n)
 \qquad\Longrightarrow\qquad
 0\in\ang{\chi_1,\ldots,\chi_n}.
\]
The extra assertion is that the cup products vanishing suffice for a
defining system to exist. When $\mu_p\not\subset K$, Maire, Min\'a\v c,
Ramakrishna and T\^an proved strong vanishing for both the absolute and
the tame Galois groups \cite{MaireMinacRamakrishnaTan2026}. When
$\mu_p\subset K$, strong vanishing can fail
\cite[Appendix~A]{GuillotMinacTopaz2018}.  For odd $p$ and number fields with
$\mu_p\not\subset K$, P\'al and Quick show that $C^\bullet(G_K,\Fp)$
fails to be genuinely $A_3$-formal \cite{PalQuick2026}.

Over number fields there are two precedents for our argument.
For triple products over global fields containing $\mu_p$, Min\'a\v c
and T\^an used Dwyer's description of vanishing as a unipotent lifting
problem. They reduced the lifting problem to the vanishing of a
degree-two cohomology class and proved a local--global principle for
that class \cite{Dwyer1975,MinacTan2015Global}. For arbitrary length,
Harpaz and Wittenberg realized the lifting problem on a homogeneous
space of $\mathrm{SL}_N$ with finite supersolvable geometric stabilizer.
A rational point gives the required lift. Starting from a defining
system, they produced local points orthogonal to the unramified Brauer
group and used the Brauer--Manin obstruction to deduce the existence
of a rational point \cite{HarpazWittenberg2023}.

Our cohomological proof makes explicit which choices in a defining
system suffice to kill the global obstruction.  When
$\mu_p\subset K$, we use similar method to show there exists a 
set of primes $S$ of density zero such that
the Massey products
vanishing property holds for $G_{K,S}$, seeing Corollary~\ref{rr:overview:cor:frob}.
Since our methods is purly cohomological and some tricks comes from other area of
 number theory, some lemmas are of independent interest and 
 inspire future projects not directly related to Massey products. 
 \subsection*{Idea of the proof in Part~I}

The germ of the idea comes from  Min\'a\v c and T\^an's proof of vanishing
of triple Massey products over global fields
\cite{MinacTan2015Global}.
Let $U_r=U_r(\F_p)$ be the upper triangular unipotent group.
Let $C$ be the center of $U_r$ and put $\overline U_r=U_r/C.$
Let $a_{i,j}$ denote the $(i,j)$-entry coordinate of $U_r$.

Giving a defining system for $(\chi_1,\chi_2,\ldots,\chi_n)$ is
equivalent to giving a homomorphism $\overline\rho:\GK\longrightarrow\overline U_{n+1}$
such that $   a_{i,i+1}\circ\overline\rho=\chi_i, $ $1\leq i\leq n.$
Let $\operatorname{pr}_{n+1,r}:
    \overline U_{n+1}(\Fp)\longrightarrow U_r(\Fp)$
be the projection onto its upper-left $r\times r$ block
($r\leq n$). Put
\[
    \rho_r=\operatorname{pr}_{n+1,r}\circ\overline\rho.
\]

Let $M\cong\Fp^{\,n-1}$ be the vector space with the
$\GK$-action given by $\rho_{n-1}$.
Let $N\cong\Fp^{\,n}$ be the vector space with the
$\GK$-action given by $\rho_n$.

Intuitively, one can think them in the following way. 
\begin{figure}[htbp]
\centering
\begin{tikzpicture}[
  every node/.style={font=\small},
  entries/.style={
    matrix of math nodes,
    row sep=2.5mm,
    column sep=1.5mm,
    nodes={anchor=center,minimum width=8mm,minimum height=5mm,inner sep=1pt}
  }
]

\matrix (G) [entries,left delimiter=(,right delimiter=)] {
  1       & \chi_1 & *       & \cdots & *            & *           & * \\
  0       & 1      & \chi_2  & \cdots & *            & *           & * \\
  \vdots  & \ddots & \ddots  & \ddots & \vdots       & \vdots      & \vdots \\
  0       & \cdots & 0       & 1      & \chi_{m-1}   & *           & * \\
  0       & \cdots & \cdots & 0      & 1            & \chi_{m}  & * \\
  0       & \cdots & \cdots & \cdots & 0            & 1           & *\\
  0       & \cdots & \cdots & \cdots & 0            & 0           & 1 \\
};

\draw[line width=.6pt]
  ([xshift=-2.5pt,yshift=2.5pt]G-1-7.north west)
  rectangle
  ([xshift=2.5pt,yshift=-2.5pt]G-6-7.south east);
\draw[line width=.6pt]
  ([xshift=-2.5pt]G-1-7.south west)
  --
  ([xshift=2.5pt]G-1-7.south east);
\draw[line width=.6pt]
  ([xshift=-2.5pt]G-5-7.south west)
  --
  ([xshift=2.5pt]G-5-7.south east);

\draw[line width=.55pt]
  ([xshift=-2.5pt,yshift=2.5pt]G-1-1.north west)
  rectangle
  ([xshift=2.5pt,yshift=-2.5pt]G-5-5.south east);

\draw[decorate,decoration={brace,amplitude=4pt}]
  ([xshift=-2.5pt,yshift=8pt]G-1-1.north west)
  --
  ([xshift=2.5pt,yshift=8pt]G-1-5.north east)
  node[midway,above=7pt] {$U_m$};

\draw[decorate,decoration={brace,mirror,amplitude=4pt}]
  ([xshift=-3pt,yshift=-7pt]G-7-1.south west)
  --
  ([xshift=3pt,yshift=-7pt]G-7-6.south east)
  node[midway,below=7pt] {$U_n$};

\draw[decorate,decoration={brace,mirror,amplitude=4pt}]
  ([xshift=-3pt,yshift=-33pt]G-7-1.south west)
  --
  ([xshift=3pt,yshift=-33pt]G-7-7.south east)
  node[midway,below=7pt] {$U_{n+1}$};

\draw[decorate,decoration={brace,amplitude=3pt}]
  ([xshift=7mm,yshift=2pt]G-1-7.north east)
  --
  ([xshift=7mm,yshift=-2pt]G-1-7.south east)
  node[midway,right=5pt] {$Z$};

\draw[decorate,decoration={brace,amplitude=4pt}]
  ([xshift=17mm,yshift=2pt]G-1-7.north east)
  --
  ([xshift=17mm,yshift=-2pt]G-5-7.south east)
  node[midway,right=5pt] {$M$};

\draw[decorate,decoration={brace,amplitude=4pt}]
  ([xshift=29mm,yshift=2pt]G-1-7.north east)
  --
  ([xshift=29mm,yshift=-2pt]G-6-7.south east)
  node[midway,right=5pt] {$N$};

\end{tikzpicture}
\end{figure}

Consider the short exact sequence
\[
    0\longrightarrow M\longrightarrow N
      \longrightarrow\Fp\longrightarrow0.
\]
It induces the exact sequence
\[
    \cdots\longrightarrow H^1(K,N)
    \longrightarrow H^1(K,\Fp)
    \xrightarrow{\delta_N}H^2(K,M)
    \longrightarrow\cdots.
\]
By Lemma~ \ref{lem:vanish1}, if
$\delta_N(\chi_n)=0$, then the Massey product vanishes.
Roughly speaking, the idea of the proof is to modify the defining system until
we obtain $\delta_N(\chi_n)=0$ in $H^2(K,M).$

Since the Massey product vanishing conjecture holds for local fields,
a naive idea is to show $ \Sha^2(K,M)=0.$
 More precisely, 
\begin{equation}\label{eq:step 1}
  \text{Modify the defining system such that } \xi:=\delta_N(\chi_n)\in \Sha^2(K,M),
\end{equation}
\begin{equation}\label{eq:step 2}
  \text{Modify the defining system such that } \Sha^2(K,M)=0.
\end{equation}
The issue \eqref{eq:step 1} can be solved by only modifying the $(1, n)$-th
 entry $a_{1,n}$ of the defining system. 
  Proposition \ref{prop:locally-zero-xi} shows that we can obtain
   \eqref{eq:step 1} by replacing $ a_{1,n}$ with $ a_{1,n}+t, $ where
    $t\in H^1(K,\Fp)$ is a character. 
    The main trick lemma \ref{lem:approximation}  is a standard trick from Kolyvagin system and Galois deformation theory. Indeed, the lemma \ref{lem:approximation} is motivated by  \cite[Proposition 10]{Ramakrishna2002}. 

For \eqref{eq:step 2}, though the final proof shows that most cases can be reduced to
construct a defining system such that $\Sha^2(K,M)=0$, this is difficult at first glance. We will study smaller group than $\Sha^2(K,M)$

Let $Z\cong\Fp$ be a trivial $\GK$-module, regarded as a
submodule of $M$. An observation made by Lemma~\ref{lem:xi-scalar} shows that $\delta_N(\chi_n)$ also belongs to the image of $  i_*:H^2(K,Z)\to  H^2(K,M).$
In fact,
\[
    \delta_N(\chi_n)
    =i_*\!\left(\sum_{r=2}^{n}
      a_{1,r}\cup a_{r,n+1}\right).
\]
Although it is difficult to show $\Sha^2(K,M)=0$, it is
enough to prove
\begin{equation}\label{eq:step 3}
   \operatorname{im}\!\left(
       H^2(K,Z)\longrightarrow H^2(K,M)
    \right)\cap\Sha^2(K,M)=0.
\end{equation}
Hence, we can replace goal \eqref{eq:step 2} by goal \eqref{eq:step 3}. By Lemma \ref{lem:relative-PT}, the equation \eqref{eq:step 3}
is equivalent to 
\[      \operatorname{coker}\left(
        \Sha^1(K,W^D)\longrightarrow\Sha^1(K,M^D)
    \right)^\vee=0.\]

Although our method treats the cases $\mu_p\subset K$ and
$\mu_p\not\subset K$ simultaneously, for simplicity to explain
the idea of the proof,  let us temporarily assume $\mu_p\subset K$.
Hence, we can identify Cartier duals with linear duals.
The structure of $\Sha^2(K,M)$ is difficult to calculate, but
its dual $ \Sha^2(K,M)^\vee\cong\Sha^1(K,M^\vee)$
is easier to calculate. Let $L/K$ be a finite extension such that
$G_L$ acts trivially on $M^\vee$. Put $  H=\operatorname{Gal}(L/K).$
Set
\[
    H^1_{\mathrm{loc}}(H,M^\vee)
    =\ker\!\left(
      H^1(H,M^\vee)
      \longrightarrow
      \prod_{\substack{C\leq H\\ C\text{ cyclic}}}
      H^1(C,M^\vee)
    \right),
\]
where $C$ runs over all cyclic subgroups of $H$.

Lemma~\ref{lem:sha-cyclic} shows that $ \Sha^1(K,M^\vee)
    \subseteq H^1_{\mathrm{loc}}(H,M^\vee).$
Corollary~\ref{cor:cyclic-dual} further shows that,
for a ``good'' choice of $H$, we have $ H^1_{\mathrm{loc}}(H,M^\vee)=0$
in most cases. Roughly speaking, a ``good'' choice means that
the image of the defining system $\overline\rho$ should be as
large as possible in $\overline U_{n+1}$. In the exceptional case where
$H^1_{\mathrm{loc}}(H,M^\vee)\neq0$, we can show that $ H^1_{\mathrm{loc}}(H,M^\vee)\cong\Fp$
and give an explicit construction of a cocycle representing its
generator.

The surprisingly simple structure of
$H^1_{\mathrm{loc}}(H,M^\vee)$ saves everything.
The motivation for studying $H^1_{\mathrm{loc}}$ comes from
\cite{MinacTan2015Global}, where this group has
demonstrated its power in proving Massey product vanishing.
The close relation between $\Sha^1(K,M^\vee)$ and
$H^1_{\mathrm{loc}}(H,M^\vee)$ may also be understood intuitively
as follows.

For $H=\operatorname{Gal}(L/K)$, let $v$ be a prime unramified
in the extension $L/K$. Then the decomposition group $    D_v=\operatorname{Gal}(L_w/K_v)$
is cyclic and generated by $\operatorname{Frob}_v$.
Hence, if a cocycle $f\in Z^1(H,M^\vee)$ represents a class
in $H^1_{\mathrm{loc}}(H,M^\vee)$, its localization satisfies $    [f_v]=0$
at every place $v$ unramified in $L/K$.
The  class $[f]$ lies in $\Sha^1(K,M^\vee)$ if and only
if its localization $[f_v]$ also vanishes at every place $v$
ramified in $L/K$.

Lastly, we compare our method with original proof of triple Massey products vanishing for number fields by \cite{MinacTan2015Global}.

Let
\[
A=
\left\{
\begin{pmatrix}
1 & 0 & a & b\\
0 & 1 & 0 & c\\
0 & 0 & 1 & 0\\
0 & 0 & 0 & 1
\end{pmatrix}
: a,b,c\in\mathbb F_p
\right\}
\subseteq U_4(\mathbb F_p).
\]
We have a short exact sequence
\[
1\longrightarrow A
\longrightarrow U_4(\mathbb F_p)
\xrightarrow{(a_{12},a_{23},a_{34})}
\Delta_3=\mathbb F_p^3
\longrightarrow 1.
\]
This induces an action of $\Delta_3$ on the abelian
group $A\cong\mathbb F_p^3$.
Given a homomorphism $(\chi_1,\chi_2,\chi_3):
G_K\to\Delta_3,$
we obtain an induced action of $G_K$ on $A$.

They show that the triple Massey product vanishes
if  $\operatorname{Sha}^2(K,A)=0.$
By Poitou--Tate duality, it suffices to prove $\operatorname{Sha}^1(K,A^\vee)=0.$
This is achieved by embedding $\operatorname{Sha}^1(K,A^\vee)
\hookrightarrow
H^1_{\mathrm{loc}}(H,A^\vee),$
where $H$ is the image of the Galois action on
$A^\vee$.
They prove that $H^1_{\mathrm{loc}}(H,A^\vee)=0$
through an explicit calculation of the
$\Delta_3$-module structure of $A^\vee$.

In our method, we consider a different module
\[
M=
\left\{
\begin{pmatrix}
1 & 0 & 0 & \cdots & 0 & *\\
0 & 1 & 0 & \cdots & 0 & *\\
0 & 0 & 1 & \cdots & 0 & *\\
\vdots & \vdots & \vdots & \ddots
       & \vdots & \vdots\\
0 & 0 & 0 & \cdots & 1 & *\\
0 & 0 & 0 & \cdots & 0 & 1
\end{pmatrix}
\right\}
\subseteq U_n(\mathbb F_p).
\]
Consider the short exact sequence
\[
1\longrightarrow M\cong\mathbb F_p^{n-1}
\longrightarrow U_n(\mathbb F_p)
\xrightarrow{\operatorname{pr}_{n,n-1}}
U_{n-1}(\mathbb F_p)
\longrightarrow 1.
\]
This induces an action of $U_{n-1}(\mathbb F_p)$
on the abelian group $M\cong\mathbb F_p^{n-1}$.
A homomorphism $\rho_{n-1}:G_K\to U_{n-1}(\mathbb F_p)$
therefore induces an action of $G_K$ on $M$.

Similar to the preceding idea, a naive goal is
to prove $\operatorname{Sha}^2(K,M)=0,$
which is too difficult.
Instead, we reduce the problem to showing that
\[
\operatorname{im}\left(
H^2(K,Z)\longrightarrow H^2(K,M)
\right)
\cap
\operatorname{Sha}^2(K,M)
=0.
\]
Similarly, we study
$\operatorname{Sha}^1(K,M^\vee)$
by Poitou--Tate duality and consider the embedding $\operatorname{Sha}^1(K,M^\vee)
\hookrightarrow
H^1_{\mathrm{loc}}(H,M^\vee),$
where $H$ is the ``largest possible'' image
of the Galois representation $\rho_{n-1}$.
We then study the structure of $H^1_{\mathrm{loc}}(H,M^\vee)$
through an explicit calculation of the
$H$-module structure of $M^\vee$.

\subsection*{Structure of Part~I}
In Section~2, we prepare some preliminary results.
In Section~4, we give an explicit description of
$H^1_{\mathrm{loc}}(H,M^\vee)$ when defining system $\overline\rho$ is a
``good '' choice.  
In Section~3, we prepare a lemma that implies the existence
of such a ``good choice'' of defining system.
Then, in Section~5, we show that we can further modify the
defining system such that
$\operatorname{im}\!\left(
      H^2(K,Z)\longrightarrow H^2(K,M)
    \right)\cap\Sha^2(K,M)=\{0\}.$
In Section~6, we further modify the defining system by
$ a_{1,n}\longmapsto a_{1,n}+t, $  $t\in H^1(K,\Fp).$
We show that there exists a character $t$ such that
$  \delta_{N_t}(\chi_n)=0,$
which completes our proof.

\subsection{Part~II}

It is easy to see that the method developed in this paper
can be extended to arbitrary global fields. The approach
of \cite{HarpazWittenberg2023} first relates the vanishing
of Massey products to the existence of rational points
on certain splitting varieties and then uses the
Brauer--Manin obstruction to establish the existence
of such rational points. This approach is also expected
to extend to arbitrary global fields.

To illustrate the advantages of our purely cohomological
approach, we next investigate the Massey vanishing property
for $G_{K,S}$, where $S$ is a possibly infinite set of
primes of $K$ and $G_{K,S}$ denotes the Galois group of
the maximal extension of $K$ unramified outside $S$.
To the best of the author's knowledge, it is not clear
whether the geometric approach of
\cite{HarpazWittenberg2023} can be adapted to address
this question.

While Part~I is devoted to the Massey vanishing property
for $\mathcal{C}^{\bullet}(G_K,\F_p)$, Part~II focuses on
the  Massey vanishing property for
$\mathcal{C}^{\bullet}(G_{K,S},\F_p)$ by the same strategy. 

We assume the following condition for whole Part~II,
\begin{equation}\label{rr:overview:eq:standing}
    \mu_p \subseteq K, \qquad S_p \cup S_\infty \subseteq S.
\end{equation}
Here $S_p$ and $S_\infty$ denote the places above $p$
and the archimedean places, respectively.

We will define two conditions $(\mathrm{D1})$ and $(\mathrm{D2})$ on $S$
 in Definition~\ref{rr:def:ranktwo}.
The two conditions $(\mathrm{D1})$ and $(\mathrm{D2})$ on $S$
 are together equivalent to the following
property on the set of primes $S$.

\begin{property}
The set $S$ has this property if, for every elementary abelian
$p$-extension $L/K$ of rank at most two unramified outside a finite
subset of $S$ and every subgroup $C\subseteq\Gal(L/K)$ of order $p$,
$S$ contains infinitely many finite places $v$ unramified in $L$
such that $\langle\Frob_v(L/K)\rangle=C$.
\end{property}

The main results in Part~II is to prove the following theorem. 
\begin{theorem}\label{rr:overview:thm:main}
Assume \eqref{rr:overview:eq:standing}.  If $S$ satisfies $(\mathrm{D1})$ and
$(\mathrm{D2})$ for every finite $B$ with
$S_p\cup S_\infty\subseteq B\subseteq S$, then $G_{K,S}$ has the Massey vanishing property for every length
$n\geq3$.
\end{theorem}

For each finite $B$ with $S_p\cup S_\infty\subseteq B\subseteq S$ and Massey prodcuts $<\chi_1,\cdots,\chi_n>$
defined over $G_{K,B}$, Theorem~\ref{rr:thm:uniform}
then gives a control of the size of enlargement $B\subset B'\subseteq S$ such that 
the Massey product $<\chi_1,\cdots,\chi_n>$ contains zero after inflation to $G_{K,B'}$.

The sufficient density criterion below is a consequence of Theorem~\ref{rr:overview:thm:main}.
 
 \begin{theorem}\label{rr:overview:thm:density}
Assume \eqref{rr:overview:eq:standing}, and suppose the set of finite places in $S$ has
Dirichlet density $\delta(S)$.  If
\begin{equation}\label{rr:overview:eq:delta}
             \delta(S)>\delta_p:=1-\frac{p-1}{p^2},
\end{equation}
then $G_{K,S}$ has Massey products vanishing property for all $n\geq3$.
\end{theorem}

We will define the Frobenius condition $(\mathrm{Frob}_p)$ on $S$ in Definition~\ref{rr:def:ranktwo}.
We will show that if $S$ satisfies $(\mathrm{Frob}_p)$, then it also satisfies $(\mathrm{D1})$ and
$(\mathrm{D2})$. Frobenius condition 
 $(\mathrm{Frob}_p)$ is much easier to control and we can 
 construct the following special set $S$.

\begin{corollary}\label{rr:overview:cor:frob}
Under \eqref{rr:overview:eq:standing}, there exists a  set of primes $S$ of Dirichlet density zero such that $G_{K,S}$ has Massey products vanishing property for all $n\geq3$.
\end{corollary}

Proposition~\ref{rr:prop:small} gives examples of positive density.
If a finite Galois extension $L/K$ is disjoint from the maximal pro-$p$
extension of $K$, the primes splitting completely in $L$ have Dirichlet
density $1/[L:K]$ and satisfy $(\mathrm{Frob}_p)$. Let $S$ consist of
 primes splitting completely in $L/K$  together with $S_p\cup S_\infty$. 
 Then $G_{K,S}$ has the Massey vanishing property for all $n\geq3$.

\subsection*{Idea of proof of Part~II}

Part~II follows the strategy of Part~I. Conditions $(\mathrm{D1})$
and $(\mathrm{D2})$ allow us to prove the analogues for $G_{K,S}$ of
the lemmas used in Part~I. The main change is the following.

Recall that in Part~I we seek a defining system for which
\eqref{eq:step 3} holds, that is,
\[
  \im\bigl(H^2(K,Z)\longrightarrow H^2(K,M)\bigr)
  \cap\Sha^2(K,M)=0.
\]
By Lemma~\ref{lem:relative-PT}, this is equivalent to the surjectivity of
\[
  \Sha^1(K,W^D)\longrightarrow\Sha^1(K,M^D).
\]
Since $\mu_p\subseteq K$ in Part~II, we may fix an identification
$\mu_p\simeq\Fp$ and identify the Cartier dual $M^D$ with the linear
dual $M^\vee$. In Part~I, we control the cokernel of the displayed
map using the inclusion
\[
  \Sha^1(K,M^\vee)\hookrightarrow\hc(H,M^\vee),
\]
where $H=\Gal(L/K)$ for a finite Galois extension $L/K$ splitting
$M^\vee$. For the groups $H$ used in Part~I, we can compute
$\hc(H,M^\vee)$ explicitly.

In Part~II, we seek a finite set of places $U\subseteq S$ and a
defining system for which
\[
  \im\bigl(H^2(G_{K,U},Z)\longrightarrow H^2(G_{K,U},M)\bigr)
  \cap\Sha^2_U(M)=0.
\]
By finite-set Poitou--Tate duality, the corresponding condition is
the surjectivity of
\[
  \Sha^1_U(W^\vee)\longrightarrow\Sha^1_U(M^\vee).
\]
Here local triviality is tested only at the places in $U$, so the
inclusion into $\hc(H,M^\vee)$ used in Part~I need no longer hold.
One way to adapt the argument is to vary the family of subgroups
on which we test a class. Recall that for an $H$-module $A$,
\[
  \hc(H,A):=\ker\!\left(H^1(H,A)\longrightarrow
    \prod_{\substack{C\leq H\\ C\text{ cyclic}}} H^1(C,A)\right).
\]
We can modify the definition of $\hc(H,A)$ to allow for a more general family of subgroups. 
For a family $\mathcal D$ of subgroups of $H$, set
\[
  H^1_{\mathcal D}(H,A):=\ker\!\left(H^1(H,A)\longrightarrow
    \prod_{C\in\mathcal D} H^1(C,A)\right).
\]
Taking $\mathcal D$ to be a family of all cyclic subgroups recovers $\hc(H,A)$. A suitable choice
of $\mathcal D$ would allow us to follow exactly the same strategy of Part~I,
but the resulting groups $H^1_{\mathcal D}(H,A)$ are more tedious to compute.

Recall our goal is to make the cokernel of
$\Sha^1_U(W^\vee)\to\Sha^1_U(M^\vee)$ vanish. We identify this cokernel with the space
$D_\gamma$ in \eqref{rr:eq:Dgamma}. Translating the calculation of $H^1_{\mathcal D}(H,A)$ 
into the language of $D_\gamma$, we see that working directly with $D_\gamma$ simplifies the
calculation and is more intuitive. Hence, we will present the argument of the Part~II using $D_\gamma$
 instead of $H^1_{\mathcal D}(H,A)$.
Each modification of the first row in
Proposition~\ref{rr:prop:prepared} strictly decreases the dimension of $D_\gamma$
until the cokernel $D_\gamma$ vanishes.

\subsection*{Acknowledgement}
The author would like to thank Preston Wake for introducing
him to Massey products and for  discussions on the
Massey vanishing conjecture. The author is deeply grateful
to J\'an Min\'a\v{c} for his interest in the author's thesis
and for encouraging him to apply techniques from number theory
to the Massey vanishing conjecture. 
The author also benefited greatly from participating in the
Workshop on Galois Cohomology and Massey Products:
A Conference in Honour of J\'an Min\'a\v{c}'s 71st Birthday.

\subsection*{Usage of AI and future research direction}

AI was used to search for relevant references and to assist
with Latex writting, in particular,  converting the author's handwritten notes into Latex code.

The Part~I was developed by the author. After the first draft of Part~I was completed, AI was asked
to generate a referee report and examine the correctness of
the proofs. In its referee report, AI suggested a simplified
argument for modifying the defining system so that its image
is sufficiently large, which is now presented as
Proposition~\ref{prop:properize-simple}.
AI also proposed a shorter proof of
Lemma~\ref{lem:local-scalar-image} using Poitou--Tate duality.
However, the author chose to retain the original proof,
as it highlights the surjectivity of the cup product map
with a nonzero character in the relevant local setting.
This property provides the motivation for modifying only
the $(1,n)$-th entry $a_{1,n}$ of the defining system
to obtain \eqref{eq:step 1}.
The original proof was therefore retained to emphasize
the role of this property in the overall argument.

When AI was asked to suggest potential journals for
submission and to assess the novelty of the paper,
it surprisely identified that the special cases
$m=2,3$ of Theorem~\ref{thm:cyclic-natural}
has been studied by Dvornicich and Zannier
\cite{DvornicichZannier2001}.
Their work concerns a problem completely unrelated to
Massey products. One of their main results states that
if a point $P \in E(K)$ on an elliptic curve $E$ over
a number field $K$ is divisible by $p$ in $E(K_v)$
for almost all places $v$ of $K$, then it is divisible
by $p$ in $E(K)$.
A natural direction for future research is to investigate
whether Theorem~\ref{thm:cyclic-natural} can be used
to generalize the results of \cite{DvornicichZannier2001}, which is in preparation.

After completing Part~I, the author was motivated to
investigate the Massey vanishing property for $G_{K,S}$
in order to compare the purely
cohomological approach developed in this paper over
the geometric approach of \cite{HarpazWittenberg2023}.
This investigation constitutes Part~II of the paper.
Part~II follows the same general strategy as Part~I.
Several lemmas in Part~II were obtained with the
assistance of AI, using the original proofs in Part~I
as a starting point.

Part~II raises several natural questions for future
research. For instance, is the density bound obtained
in Theorem~\ref{rr:overview:thm:density} sharp?
Can the assumptions \eqref{rr:overview:eq:standing}
of Part~II be weakened or removed altogether?  

It is known that the Massey vanishing property does not hold when we replace
$\F_p$ with $\mathbb Z/ p^r \mathbb Z$ for $r>1$. If we replace
$\F_p$ with a Tate twist $\F_p(n)$, the methods
developed in this paper could be adapted  to show the Massey product vanishing 
property holds for $G_{K}$.
Harpaz and Wittenberg proved this vanishing for Tate twists by their
geometric method as well \cite[Theorem~7.4]{HarpazWittenberg2023}.
Since lemma \ref{lem:approximation}  is inspired by  \cite[Proposition 10]{Ramakrishna2002}
from Galois deformation theory, one may wonder if we replace
$\F_p$ with $ad^0(\bar\rho)$, where $\bar\rho$ is
 a residual Galois representation of a modular form, 
whether Massey product vanishing property holds. Can we add some conditions on 
$\bar\rho$ to guarantee the Massey product vanishing property holds ?

The author has independently checked all mathematical arguments and
 takes full responsibility for the correctness of the paper.

 \part*{Part I. Massey products vanishing for \texorpdfstring{$G_K$}{G\_K}}
\section{Cochains, unitriangular groups, and duality}
\label{sec:preliminaries}

All cochains and homomorphisms from profinite groups are
continuous, and all modules are given the discrete topology.
Recall that for a finite $G_K$-module $A$ and a cochain
$c \in \mathcal{C}^1(G_K,A)$, the inhomogeneous differential gives
\[
(\partial c)(g,h)
= g c(h) - c(gh) + c(g).
\]
For $a,b \in \mathcal{C}^1(G_K,\mathbb F_p)$, we write $(a\cup b)(g,h)=a(g)b(h)$.

\subsection{Defining systems and Massey products}

Write $U_r=U_r(\mathbb F_p)$ for the upper triangular
unipotent group. Let $E_{ij}$ denote the matrix with
$1$ in the $(i,j)$-th entry and $0$ in all other entries.
Put
\[
C=\left\{
I+tE_{1,n+1}\mid t\in\mathbb F_p
\right\}.
\]
Then $C$ is the center of $U_{n+1}$. Put $\overline{U}_{n+1}=U_{n+1}/C.$
Let $a_{ij}$ denote the $(i,j)$-th entry of $U_{n+1}$.
We can view $a_{ij}$ as a map
\[
a_{ij}:U_{n+1}\longrightarrow\mathbb F_p
\]
by taking the $(i,j)$-th entry of the matrix.

Giving a defining system for
$(\chi_1,\chi_2,\ldots,\chi_n)$
is equivalent to giving a homomorphism
\[
\overline{\rho}:G_K\longrightarrow\overline{U}_{n+1}
\]
such that $a_{i,i+1}\circ\overline{\rho}=\chi_i.$
One can check that $\sum_{r=2}^{n}
a_{1,r}\cup a_{r,n+1}$
is a cocycle in $Z^2(K,\mathbb F_p)$. Put
\[
\beta=
\left[
\sum_{r=2}^{n}
a_{1,r}\cup a_{r,n+1}
\right].
\]
We call $\beta$ the Massey product
$\langle\chi_1,\chi_2,\ldots,\chi_n\rangle_{\overline{\rho}}$
with respect to the defining system $\overline{\rho}$. Some  may define $\langle\chi_1,\chi_2,\ldots,\chi_n\rangle_{\overline{\rho}}$ as $(-1)^n\beta$ due to different conventions. It does not matter since we only care about when it vanishes. 
The multi-valued Massey product
$\langle\chi_1,\chi_2,\ldots,\chi_n\rangle$
can be viewed as the set
\[
\langle\chi_1,\chi_2,\ldots,\chi_n\rangle
=
\left\{
\langle\chi_1,\chi_2,\ldots,\chi_n\rangle_{\overline{\rho}}
\;\middle|\;
\overline{\rho}\text{ is a defining system}
\right\}.
\]
Allowing the defining system to vary therefore gives the equivalence
\begin{equation}\label{eq:dwyer}
0\in\ang{\chi_1,\ldots,\chi_n}
\quad\Longleftrightarrow\quad
\exists\rho:\GK\longrightarrow\un_{n+1}
\text{ with } a_{i,i+1}\circ\rho(g)=\chi_i(g).
\end{equation}
This is  Dwyer's correspondence
\cite[Theorem 2.4]{Dwyer1975}; see also
\cite[Theorem 4.1]{MinacTan2015Global}. 
We say the Massey products $\ang{\chi_1,\ldots,\chi_n}$ vanishes if $0\in\ang{\chi_1,\ldots,\chi_n} $.
\begin{lemma}\label{lem:zero-entry}
If a defining system exists and some $\chi_j=0$, then the Massey products  $\ang{\chi_1,\ldots,\chi_n}$ vanishes.
\end{lemma}
\begin{proof}
Denote the upper-left $j\times j$ block of
$\overline{\rho}$ by $\rho_j$.
Denote the lower-right
$(n+1-j)\times(n+1-j)$ block of
$\overline{\rho}$ by $\rho_j'$.
Then
\[
g \longmapsto
\begin{pmatrix}
\rho_j(g) & 0 \\
0 & \rho_j'(g)
\end{pmatrix}
\]
gives a homomorphism from $G_K$ to
$U_{n+1}(\mathbb F_p)$.
\end{proof}

\subsection{Poitou--Tate duality}

For a finite $\F_p[\GK]$-module $A$, denote its linear dual as 
\[
A^\vee=\Hom_{\F_p}(A,\F_p), 
\]
and denote its Cartier dual as
\[A^D=\Hom(A,\mu_p)=A^\vee\otimes_{\F_p}\mu_p.\]

Let $\mu_p$ be the group of the $p$-th roots of the unity. When  $\mu_p\subset K$, we may identified two duals.
For $i=1,2$, set
\[
\Sha^i(K,A)=
\ker\left(H^i(K,A)\longrightarrow\prod_v H^i(K_v,A)\right).
\]
\cite[Theorem 8.6.7]{NeukirchSchmidtWingberg2008} gives a perfect, functorial pairing of finite groups
\begin{equation}\label{eq:PT}
\Sha^2(K,A)\times\Sha^1(K,A^D)
\longrightarrow\tfrac1p\mathbf Z/\mathbf Z
\end{equation}
from Poitou--Tate duality.

\begin{lemma}\label{lem:scalar-hasse}
For every number field $K$ and prime $p$,
$\Sha^2(K,\F_p)=0$.
\end{lemma}

\begin{proof}
If $\mu_p\subseteq K$, identify $\mathbb F_p$ with $\mu_p$.
Then $H^2(K,\mathbb F_p)
=
H^2(K,\mu_p)
\cong
\operatorname{Br}(K)[p].$
By the Brauer--Hasse--Noether theorem, the localization map
$\operatorname{Br}(K)
\hookrightarrow
\prod_v \operatorname{Br}(K_v)$
is injective. Hence $\Sha^2(K,\mathbb F_p)=0.$

If $\mu_p\not\subseteq K$, consider the restriction map
$ \operatorname{res}_{K(\mu_p)/K}:
H^2(K,\mathbb F_p)
\to
H^2(K(\mu_p),\mathbb F_p).$
It induces a map
$\Sha^2(K,\mathbb F_p)
\longrightarrow
\Sha^2(K(\mu_p),\mathbb F_p).$
Since the composite $\operatorname{cor}_{K(\mu_p)/K}
\circ
\operatorname{res}_{K(\mu_p)/K}$
is multiplication by $[K(\mu_p):K]$, which is prime to $p$,
the restriction map $\operatorname{res}_{K(\mu_p)/K}$
is injective on $H^2(K,\mathbb F_p)$. Consequently, $\Sha^2(K,\mathbb F_p)=0.$
\end{proof}

\begin{lemma}\label{lem:relative-PT}
Suppose $0\longrightarrow Z\xrightarrow{i}M
\xrightarrow{\pi}W\longrightarrow 0$
is an exact sequence of finite $\mathbb F_p[G_K]$-modules.
Then Poitou--Tate duality induces a canonical isomorphism
\begin{equation}
  \operatorname{im}\left(
H^2(K,Z)\xrightarrow{i_*}H^2(K,M)
\right)\cap\Sha^2(K,M)
\cong
\operatorname{coker}\left(
\Sha^1(K,W^D)\longrightarrow\Sha^1(K,M^D)
\right)^\vee.
\end{equation}
In particular, the following conditions are equivalent:
\begin{enumerate}
    \item The natural map $  \Sha^1(K,W^D)\longrightarrow\Sha^1(K,M^D)$
    is surjective.
    \item $    \operatorname{im}\left(
    H^2(K,Z)\xrightarrow{i_*}H^2(K,M)
    \right)\cap\Sha^2(K,M)=0.$
\end{enumerate}
\end{lemma}

\begin{proof}
By the long exact sequence in cohomology, we have $\operatorname{im}(i_*)=\ker(\pi_*).$
Consequently,
\[
\operatorname{im}(i_*)\cap\Sha^2(K,M)
=
\ker\left(
\Sha^2(K,M)\xrightarrow{\pi_*}\Sha^2(K,W)
\right).
\]
By the perfectness and functoriality of Poitou--Tate
duality, 

\[
\begin{array}{ccc}
\Sha^2(K,M)&\xrightarrow{\pi_*}&\Sha^2(K,W)\\[5pt]
\Big\downarrow\vcenter{\rlap{\(\scriptstyle\cong\)}}&&
\Big\downarrow\vcenter{\rlap{\(\scriptstyle\cong\)}}\\[5pt]
\Sha^1(K,M^D)^\vee&
\xrightarrow{\ ((\pi^D)_*)^\vee\ }&
\Sha^1(K,W^D)^\vee.
\end{array}
\]
The map
\[
\Sha^2(K,M)\xrightarrow{\pi_*}\Sha^2(K,W)
\]
is dual to the map
\[
\Sha^1(K,W^D)\xrightarrow{(\pi^D)_*}
\Sha^1(K,M^D).
\]
The desired canonical isomorphism follows from the
exactness of the duality functor. The equivalence
of the two conditions is immediate.
\end{proof}

\subsection{First local cohomology group}

Let $H$ be a finite group and let $A$ be a finite $H$-module. Define
\[
\hc(H,A)=\ker\left(H^1(H,A)\longrightarrow
\prod_{C\leq H\text{ cyclic}}H^1(C,A)\right),
\]
where $C$ runs over all cyclic subgroup of $H$. We call it as first local cohomology groups following \cite[Definition~2.1]{AlessandriChiriviPaladino2024}. By definition, a cocycle $f$ represents a class in $ \hc(H,A)$ exactly when
\begin{equation}\label{eq:cyclic-pointwise}
f(h)\in(h-1)A\qquad \text{ for } \forall h\in H.
\end{equation}

Let $K$ be a number field and let $A$ be a finite $G_K$-module. The action $G_K$ on $A$ gives a map $\rho:G_K\to \operatorname{Aut}(A)$. Let $L/K$ be a field extension. If $\rho(G_L)=1$, in other words, $G_L$ acts on $A$ trivially, then we call $L$ is a splitting field of $A$. The smallest splitting field of $A$ corresponding to $\ker\rho$.

The following lemma is \cite[Lemma 6.1]{MinacTan2015Global}.

\begin{lemma}\label{lem:sha-cyclic}
Let $A$ be a finite $G_K$-module. Let $L/K$ be a finite Galois extension and $L$ is a splitting field of $A$. Set $H=\Gal(L/K)$. Then inflation map induces the following inclusion:
\[\Sha^1(K,A)\xhookrightarrow{} \hc(H,A)
  \]
\end{lemma}

The next observation also appears, in the same generality, in
\cite[Lemma 6.6]{PalQuick2026}.  We include its short proof for
completeness.

\begin{lemma}\label{lem:cyclotomic}
Let $M$ be a finite $\F_p[G_K]$-module. 
Suppose the action of $G_K$ on  $M$ factors through a finite $p$-group. If
$\mu_p\not\subset K$, then $\Sha^1(K,M^D)=0$. Hence,
$\Sha^2(K,M)=0$ by Poitou-Tate duality.
\end{lemma}

\begin{proof}
Let $L/K$ be the smallest splitting field of $M$.  By hypothesis, $H:=\Gal(L/K)$ is a finite $p$-group. Set $F=K(\mu_p)$. By hypothesis, $\Gamma:=\Gal(F/K)$ is nontrivial and  $[F:K]$ divides $p-1$. 
The degrees $[L:K]$ and $[F:K]$ are coprime, so $L\cap F=K$ and
$\Gal(LF/K)\cong H\times\Gamma$.

 As a Galois module, $M^D=\Hom(M,\mu_p)\cong M^\vee\otimes_{\F_p}\mu_p$. The field $LF$ is a splitting field of $M^D$.
The group $\Gamma$ acts trivially on $M^\vee$ and through the
cyclotomic character on $\mu_p$. Since $\Gamma$ acts faithfully
and nontrivially on $\mu_p$, we have
\[
H^0(\Gamma,M^D)=(M^D)^\Gamma=0.
\]
For $j\geq1$, one also has $H^j(\Gamma,M^D)=0$, because
$|\Gamma|$ is prime to $p$ and $M^D$ is $p$-primary. The
Hochschild--Serre spectral sequence for
$1\to\Gamma\to H\times\Gamma\to H\to1$ is
\[
E_2^{i,j}=H^i\bigl(H,H^j(\Gamma,M^D)\bigr)
\Longrightarrow H^{i+j}(H\times\Gamma,M^D).
\]
Since $H^j(\Gamma,M^D)=0$ for $j\geq 0$, we have $E_2^{i,j}=0$ for $i\geq 0, j\geq 0$. Hence,
$H^n(H\times\Gamma,M^D)=0$ for  $n\geq0$. In particular,
$H^1(H\times\Gamma,M^D)=0$. Hence, $\hc(H\times\Gamma,M^D)=0$. Lemma~\ref{lem:sha-cyclic} gives
$\Sha^1(K,M^D)=0$. 
\end{proof}

\section{Split embedding problem}

An \emph{embedding problem} is a tuple $(G,\varphi,\alpha)$
with a diagram
\[
\begin{tikzcd}
  & & & G \arrow[d,"\varphi"] \\
  1 \arrow[r] & N \arrow[r] & E \arrow[r,"\alpha"]
    & \overline{G} \arrow[r] & 1,
\end{tikzcd}
\]
where $G$, $\overline{G}$, $E$, and $N$ are profinite
groups, the row is exact, and $\varphi$ is surjective.

A \emph{solution} of the embedding problem
$(G,\varphi,\alpha)$ is a homomorphism
$\psi\colon G\to E$ such that
$\alpha\circ\psi=\varphi$.
A solution is called \emph{proper} if $\psi$ is surjective.

A \emph{split embedding problem} is an embedding
problem such that $\alpha$ has a section
$s\colon\overline{G}\to E$ with
$\alpha\circ s=\mathrm{id}_{\overline{G}}$.

Let $K$ be a number field. \cite[Theorem 9.6.6]{NeukirchSchmidtWingberg2008} tells us
that every split embedding problem
\[
\begin{tikzcd}
  & & & G_K \arrow[d,"\varphi"] \\
  1 \arrow[r] & N \arrow[r]
    & E \arrow[r,"\alpha"]
    & \overline{G}
      \arrow[l,bend left=16,"s"]
      \arrow[r] & 1
\end{tikzcd}
\]
has a proper solution if $\ker\alpha$ is a finite
nilpotent group and $\bar{G}$ is finite.

\begin{proposition}
\label{prop:properize-simple}
Let $q:B\twoheadrightarrow\Delta$ be an epimorphism of finite
$p$-groups, and let $\rho_0:\GK\to B$ be continuous group homomorphism with
$q\rho_0$ surjective.  There exists a continuous surjective group homomorphism
$\rho_1:\GK\twoheadrightarrow B$ such that $q\rho_1=q\rho_0$.
\end{proposition}

\begin{proof}
  Put $H:=\operatorname{im}\rho_0\subset B$ and form
the fiber product
\[
T:=B\times_{\Delta}H
=\bigl\{(b,h)\in B\times H
\mid q(b)=q(h)\bigr\}.
\]
The projection $\alpha\colon T\to H$ has a section
$s\colon H\to T$ given by $h\mapsto(h,h)$, and
$\ker\alpha$ is canonically identified with
$\ker(q)$, which is a finite $p$-group.
Thus
\[
\begin{tikzcd}
  & & & G_K \arrow[d,"\rho_0"] \\
  1 \arrow[r]
    & \ker(q)\cong\ker(\alpha) \arrow[r]
    & T \arrow[r,"\alpha"]
    & H \arrow[l,bend left=16,"s"]
        \arrow[r]
    & 1
\end{tikzcd}
\]
is a split embedding problem with finite
nilpotent $\ker(\alpha)$.
\cite[Theorem 9.6.6]{NeukirchSchmidtWingberg2008} gives us a proper solution
$\psi\colon G_K\twoheadrightarrow T$.
It is easy to see that the projection
$T\to B$ is surjective.
The composite of $\psi$ with the projection
$T\to B$ gives the required $\rho_1$.
\end{proof}

\section{First local cohomology of  unitriangular groups}

Let $U_m=U_m(\mathbb{F}_p)$ be the group of upper unitriangular
$m\times m$ matrices over $\mathbb{F}_p$. Define
\[
  \pi_m:U_m\longrightarrow\mathbb{F}_p^{m-1},\qquad
  g\longmapsto
  \bigl(a_{12}(g),a_{23}(g),\ldots,a_{m-1,m}(g)\bigr),
\]
where $a_{i,i+1}(g)$ denotes the $(i,i+1)$-entry of $g$.
For simplicity, denote
\[
  a_i:U_m\longrightarrow\mathbb{F}_p,\qquad
  a_i(g)=a_{i,i+1}(g)
\]
as projection of $g$ to its $(i,i+1)$-entry. 
Let $D\subseteq\mathbb{F}_p^{m-1}$ be a subspace and set
$H=\pi_m^{-1}(D)$. Since each $a_i$ factors through $\pi_m$,
we can also view $a_i$ as a linear form on $D$, in other words, $a_i\in \operatorname{Hom}(D,\F_p) $. And for $d\in D$, we can write 
\[
  d=\bigl(a_1(d),a_2(d),\ldots,a_{m-1}(d)\bigr).
\]
Let $V=\mathbb{F}_p^m$ be vector space of column vectors equipped the natual action of $U_m$. Denote its standard basis as $e_1,\ldots,e_m$. By restriction, $V$ is
also an $H$-module. 

The goal of the section is to prove the following theorem.
\begin{theorem}\label{thm:cyclic-natural}
 If $m=2$, then $\hc(H,V)=0$.
For $m\geq3$, the group $\hc(H,V)=0$ unless
\begin{equation}\label{eq:natural-exception}
p \text{ is odd }, \qquad a_1(D)\neq 0, \qquad a_2=\lambda a_1 \text{ for some }\lambda\in\F_p^\times.
\end{equation}
In the exceptional case $ \hc(H,V)$ has dimension one. It is generated by
the class of
\begin{equation}
f_0(g)=\tfrac12a_1(g)^2e_1+a_1(g)e_2,
\end{equation}
or equivalently by the class of $\eps(g)e_1$, where
\begin{equation}
\eps(g)=a_{13}(g)-\tfrac\lambda2a_1(g)^2.
\end{equation}
\end{theorem}

Before we prove the Theorem \ref{thm:cyclic-natural}, we need to prepare a proposition. Put $R=\ker\pi_m$. Every element $r\in R$ has the form
\[
r=
\begin{pmatrix}
1&0&*&*&\cdots&*\\
0&1&0&*&\cdots&*\\
0&0&1&0&\cdots&*\\
\vdots&&&\ddots&&\vdots\\
0&0&0&\cdots&0&1
\end{pmatrix}.
\]
Put $V^R=\{v\in V\mid rv=v\text{ for every }r\in R\}$.
\begin{proposition}\label{lem:unitriangular-local-descent}
With the notation above, there is a canonical injection
\[
  H^1_{\mathrm{loc}}(H,V)\hookrightarrow H^1(D,V^R).
\]

\end{proposition}

In Theorem \ref{thm:cyclic-natural}, we need to study the structure of $H^1_{\mathrm{loc}}(H,V)$, which is abstract by definition. However, the elements of $H^1(D,V^R)$ is easy to describe since $D\subseteq \F_p^{m-1}$ is abelian group and $V^R=<e_1,e_2>$ is two dimensional vector by Lemma \ref{lem:vr 2}.

Before prove Proposition \ref{lem:unitriangular-local-descent}, we record the elementary identities.

\begin{lemma}\label{lem:matrix-unit-identities}
For $1\le i,j\le m$, let $E_{ij}\in M_m(\mathbb{F}_p)$ denote
the matrix unit with $1$ in position $(i,j)$ and $0$ elsewhere.
Writing $\delta_{ij}$ for the Kronecker delta, we have
\[
  (E_{ij})_{k\ell}=\delta_{ik}\delta_{j\ell} \qquad
E_{ij}E_{k\ell}=\delta_{jk}E_{i\ell} =
\begin{cases}
E_{i\ell},&j=k,\\
0,&j\ne k,
\end{cases}\qquad
E_{ij}e_k=\delta_{jk}e_i
\begin{cases}
e_i,&j=k,\\
0,&j\ne k.
\end{cases}
\]
Consequently,
\[
  E_{ij}V=\mathbb{F}_p e_i.
\]
If $i\ne\ell$, then
\[
  (E_{ij}+E_{\ell j})V=\mathbb{F}_p(e_i+e_\ell).
\]
\end{lemma}

\begin{lemma}\label{lem:vr 2}
We have
\[
V^R=\mathbb F_p e_1\oplus\mathbb F_p e_2.
\]
\end{lemma}

\begin{proof}
The group $R$ is generated by the elements
$I+E_{ij}$ with $j-i\ge 2$.
Since $j\ge 3$, we have
$E_{ij}e_1=E_{ij}e_2=0$.
Therefore, $e_1,e_2\in V^R$.

Conversely, let $v\in V^R$ and write $
v=v_1e_1+v_2e_2+\cdots+v_me_m$.
For every $j\ge 3$, we have that
\[
  v
=(I+E_{1j})v=v+E_{1j}\left(\sum_{i=1}^m v_i e_i\right)
=v+v_j e_1.
 \]
Hence $v_j=0$ for every $j\ge 3$. Therefore,
$v\in\langle e_1,e_2\rangle$.
Consequently, $V^R=\mathbb F_p e_1\oplus\mathbb F_p e_2$.
\end{proof}

\begin{proof}[Proof of Proposition \ref{lem:unitriangular-local-descent} ]
Consider the exact sequence $1\longrightarrow R\longrightarrow H
  \xrightarrow{\,\pi_m\,}D\longrightarrow1$.
The inflation--restriction sequence gives
\[
  0\longrightarrow H^1(D,V^R)
  \xrightarrow{\operatorname{inf}}H^1(H,V)
  \xrightarrow{\operatorname{res}}H^1(R,V)^D.
\]
Let $f\in Z^1(H,V)$ represent a class
$[f]\in H^1_{\mathrm{loc}}(H,V)$. By exactness, to prove the proposition, it suffices
to show that $\operatorname{res}[f]=0$.

If $m=2$, then $H$ is cyclic, so
$H^1_{\mathrm{loc}}(H,V)=0$ by definition. Nothing needs to prove when $m=2$. Assume
$m\ge3$. The group $R$ is generated by $I+E_{ij} $ for $j-i\ge2$.
By \eqref{eq:cyclic-pointwise} and Lemma~\ref{lem:matrix-unit-identities},
\[
  f(I+E_{ij})\in E_{ij}V=\mathbb{F}_p e_i.
\]
Thus there are coefficients $c_{ij}\in\mathbb{F}_p$ such that
$f(I+E_{ij})=c_{ij}e_i$.

Consider two distinct generators $r_{ij}$ and $r_{\ell j}$
in the same column.
The cocycle identity yields
\begin{align*}
  f((I+E_{ij})(I+E_{\ell j}))
    &=f(I+E_{ij})+(I+E_{ij})f(I+E_{\ell j})\\
    &=c_{ij}e_i+(I+E_{ij})c_{\ell j}e_\ell\\
    &=c_{ij}e_i+c_{\ell j}e_\ell.
\end{align*}
The last equality follows $E_{ij}e_\ell=0$ by $j\neq l$ since $j-l\geq 2$. On the other hand,\begin{align*}
f\bigl((I+E_{ij})(I+E_{\ell j})\bigr)
&= f\bigl(I+E_{ij}+E_{\ell j}+E_{ij}E_{\ell j}\bigr)\\
&= f\bigl(I+E_{ij}+E_{\ell j}\bigr)\in (E_{ij}+E_{\ell j})V= \mathbb{F}_p(e_i+e_\ell).
\end{align*}
It follows that $c_{ij}=c_{\ell j}$. Thus, for each $j\ge3$,
the coefficients $c_{i,j}$ in the same column are equal. We denote $c_j=c_{i,j}$ for simplicity. 

Put $ v=\sum_{j=3}^{m}c_je_j\in V$,
and let $\partial v$ denote its coboundary,
$(\partial v)(g)=(g-I)v$. Define $f'=f-\partial v$.
Then $[f']=[f]$ in $H^1(H,V)$, and for every $j-i\ge2$,
\begin{align*}
  f'(I+E_{ij})
    &=f(I+E_{ij})-E_{ij}v\\
    &=c_je_i-E_{ij}\sum_{k=3}^{m}c_ke_k\\
    &=c_je_i-c_je_i=0.
\end{align*}
Since $I+E_{ij}$ generate $R$, the cocycle identity
implies $f'|_R=0$. Consequently,
\[
  \operatorname{res}[f]
   =\operatorname{res}[f']=0\quad\text{in }H^1(R,V).
\]
Exactness of inflation--restriction shows that $[f]\in H^1(D,V^R)$ as claimed.
\end{proof}

\begin{remark}
One can show directly that the cocycle $f'$ constructed
in the preceding proof satisfies
$f'(H)\subseteq V^R$. Hence,$[f']\in H^1(D,V^R)$,
without explicitly invoking the inflation--restriction sequence.

Indeed, for any $r\in R$ and $g\in H$, the cocycle
identity gives
\[
f'(rg)=f'(r)+rf'(g)=rf'(g).
\]
On the other hand,
\[
\begin{aligned}
f'(rg)
=f'\bigl(g(g^{-1}rg)\bigr)
=f'(g)+g f'(g^{-1}rg)
=f'(g).
\end{aligned}
\]
The last equality follows from $g^{-1}rg\in R$ and $f'|_R=0$.
Consequently,
$rf'(g)=f'(g)$
for every $r\in R$ and $g\in H$. Therefore,
$f'(H)\subseteq V^R$.
\end{remark}

As mentioned above, the cocycles in $H^1(D,V^R)$
are easy to describe. Recall that
$a_i:U_m\longrightarrow\mathbb F_p$
sends $g$ to its $(i,i+1)$-entry, and we may
view $a_i$ as a linear form of
$\operatorname{Hom}(D,\mathbb F_p)$.

\begin{proposition}\label{prop:structure over D}
Assume that $a_1(D)\neq0$.
Let $[f]$ be a class in $H^1(D,V^R)$.
Then we can choose a cocycle representative $f$
of the form
\[
f(d)=\alpha(d)e_1+\beta(d)e_2,
\]
where
\begin{equation}\label{eq:forms1}
\alpha=
\begin{cases}
\dfrac{c}{2}a_1^2+\ell,
    & \text{if }p\text{ is odd},\\[6pt]
\ell,
    & \text{if }p=2,
\end{cases}
\qquad
\beta=\begin{cases}
ca_1
    & \text{if }p\text{ is odd},\\[6pt]
0,
    & \text{if }p=2,
\end{cases},
\end{equation}
with $c\in\mathbb F_p$ and
$\ell\in\operatorname{Hom}(D,\mathbb F_p)$.
\end{proposition}

\begin{proof}

The action of $g\in U_m$ on
$(v_1,v_2,\ldots,v_m)\in\mathbb F_p^m$
is given by
\[
\begin{aligned}
g\cdot
\begin{pmatrix}
v_1\\
v_2\\
v_3\\
\vdots\\
v_m
\end{pmatrix}
&=
\begin{pmatrix}
1&a_1(g)&a_{13}(g)&\cdots\\
0&1&a_2(g)&\cdots\\
0&0&1&\cdots\\
\vdots&\vdots&\vdots&\ddots\\
0&0&0&\cdots
\end{pmatrix}
\begin{pmatrix}
v_1\\
v_2\\
v_3\\
\vdots\\
v_m
\end{pmatrix}
=
\begin{pmatrix}
v_1+a_1(g)v_2+a_{13}(g)v_3+\cdots\\
v_2+a_2(g)v_3+\cdots\\
v_3+\cdots\\
\vdots
\end{pmatrix}.
\end{aligned}
\]
Hence, we can write the action of $d=(a_1(d),a_2(d),\ldots,a_{m-1}(d))\in D$
on $v=v_1e_1+v_2e_2\in V^R$
as
\[d\cdot
\begin{pmatrix}
v_1\\
v_2
\end{pmatrix}
=
\begin{pmatrix}
1&a_1(d)\\
0&1
\end{pmatrix}
\begin{pmatrix}
v_1\\
v_2
\end{pmatrix}
=
\begin{pmatrix}
v_1+a_1(d)v_2\\
v_2
\end{pmatrix}.
\]
In particular, 
\begin{equation}\label{eq:d action}
  d\cdot e_1=e_1,\qquad
d\cdot e_2=a_1(d)e_1+e_2
\end{equation}

Consider the cocycle identity for $f$.
For any $d,e\in D$, we have
\[
\begin{aligned}
f(d+e)
&=f(d)+d\cdot f(e)\\
&=\alpha(d)e_1+\beta(d)e_2
  +\alpha(e)d\cdot e_1
  +\beta(e)d\cdot e_2\\
&=\alpha(d)e_1+\beta(d)e_2
  +\alpha(e)e_1
  +\beta(e)a_1(d)e_1
  +\beta(e)e_2.
\end{aligned}
\]
Therefore,
\begin{equation}\label{eq:alpha1}
\alpha(d+e)
=
\alpha(d)+\alpha(e)+a_1(d)\beta(e)
\end{equation}
\[
\beta(d+e)=\beta(d)+\beta(e).
\]
Since 
$\alpha(d+e)=\alpha(e+d)= \alpha(e)+\alpha(d)+a_1(e)\beta(d)$, we have
\[
a_1(d)\beta(e)=a_1(e)\beta(d).
\]
As $a_1\neq0$, there exists $c\in\mathbb F_p$
such that
\begin{equation}\label{eq:beta1}
  \beta=ca_1.
\end{equation}

Suppose $p=2$. By \eqref{eq:alpha1}, then
$
0
=\alpha(2d)
=2\alpha(d)+ca_1(d)^2
=ca_1(d)^2$.
Since $a_1\neq0$, we obtain $c=0$.
Consequently, $\alpha$ is linear and $\beta=0$.

Suppose that $p$ is odd. Define
$\ell=\alpha-\frac{c}{2}a_1^2$.
By \eqref{eq:alpha1} and \eqref{eq:beta1}, one checks that
\[\begin{aligned}
  \ell(d+e)&=\alpha(d+e)-\frac{c}{2}(a_1(d)+a_1(e))^2
  \\ &= \alpha(d)-\frac{c}{2}a_1(d)^2+\alpha(e)-\frac{c}{2}a_1(e)^2
  \\ & =\ell(d)+\ell(e).
\end{aligned}
\]
Thus $\ell\in\operatorname{Hom}(D,\mathbb F_p)$.
\end{proof}

\begin{remark}

If $a_1(D)=0$, then the action of $D$ on $V^R$
is trivial by \eqref{eq:d action}. Hence
\[
H^1(D,V^R)
=
\operatorname{Hom}(D,V^R)
\cong D^\vee\oplus D^\vee,
\]
where $D^\vee=\operatorname{Hom}(D,\mathbb F_p)$.
Every cocycle $f$ is of the form
$f(d)=\alpha(d)e_1+\beta(d)e_2$,
where $\alpha,\beta\in D^\vee$.
Indeed, one can show that
  \[
H^1(D,V^R)\cong
\begin{cases}
D^\vee\oplus D^\vee,
& a_1=0,\\[4pt]
D^\vee/\mathbb F_pa_1,
& a_1\neq0,\ p=2,\\[4pt]
(D^\vee/\mathbb F_pa_1)\oplus\mathbb F_p,
& a_1\neq0,\ p\text{ odd}.
\end{cases}
\]
\end{remark}

We are now ready to prove Theorem \ref{thm:cyclic-natural}.
For a class $[f]\in H^1(D,V^R)$, its inflation
belongs to $H^1_{\mathrm{loc}}(H,V)$ if and only if
condition \eqref{eq:cyclic-pointwise} is satisfied, namely,
\[
f(g)\in(g-I)V
\qquad\text{for every }g\in H.
\]
In the proof of Proposition \ref{lem:unitriangular-local-descent}, we have already
used this condition for elements $g\in R$.
However, we have not yet imposed it for
elements $g\in H\setminus R$.
We shall see that these additional conditions force
$[f]=0$ unless $p$ is odd and
$ a_1\neq0,a_2=\lambda a_1$,
for some $\lambda\in\mathbb F_p^\times$.
This will establish Theorem \ref{thm:cyclic-natural}.

\begin{proof}[Proof of Theorem \ref{thm:cyclic-natural}]
  
If $m=2$, then $H$ is cyclic, so
$H^1_{\mathrm{loc}}(H,V)=0$ by definition. Nothing needs to prove when $m=2$. Assume
$m\ge3$.
For each $d\in D$, choose its preimage
$g_d\in H$ whose diagonal entries are all $1$,
whose next-diagonal are given by $d$,
and whose remaining entries are zero.
Equivalently,
\[
g_d
=
I+\sum_{i=1}^{m-1}a_i(d)E_{i,i+1}.
\]

Let $[f]$ be a class in $\hc(H,V)$. By Proposition~\ref{lem:unitriangular-local-descent}, we can choose a representative $f\in \mathcal{C}^1(H,V)$ such that $f|_R=0$ and $f(h)\in V^R=\F_pe_1\oplus\F_pe_2$ for every $h\in H$. Since $H/R=D$, we can write it as $f(d)=f(g_d)=\alpha(d)e_1+\beta(d)e_2$.

If $a_1(d)=0$, the first row of $g_d-I$
is zero. Hence, $ (g_d-I)V\subseteq<e_2,e_3,\cdots,e_m>$.  By condition  \eqref{eq:cyclic-pointwise}, $f(g_d)\in(g_d-I)V$. 
Hence the coefficient of $e_1$ in $f(g_d)$
must vanish. Thus,
\begin{equation}\label{eq:a1}
  a_1(d)=0\Longrightarrow \alpha(d)=0 \qquad \text{ for } d\in D.
\end{equation}

\noindent\textbf{Case 1: $a_1(D)=0$.}

Then $\alpha(d)=0$ for every $d\in D$.
Thus $f(d)\in\mathbb F_p e_2$.
Let $v=(v_1,v_2,\ldots,v_m)^T\in\mathbb F_p^m.$
We have
\[
\begin{aligned}
(g_d+E_{13}-I)v
&=
\begin{pmatrix}
0&0&1&0&\cdots\\
0&0&a_2(d)&0&\cdots\\
0&0&0&a_3(d)&\cdots\\
\vdots&\vdots&\vdots&\ddots&\ddots\\
0&0&0&\cdots&0
\end{pmatrix}
\begin{pmatrix}
v_1\\
v_2\\
v_3\\
v_4\\
\vdots
\end{pmatrix}=
\begin{pmatrix}
v_3\\
a_2(d)v_3\\
a_3(d)v_4\\
\vdots
\end{pmatrix}.
\end{aligned}
\]
Consequently,
\[
f(d)=f(g_d)=f(g_d+E_{13})\in (g_d+E_{13}-I)V
\cap\mathbb F_p e_2
=\{0\}.
\]
for every $d\in D$.
Hence $f=0$, so $[f]=0$. We conclude that $H^1_{\mathrm{loc}}(H,V)=0$ when $a_1(D)=0$.

\medskip
\noindent\textbf{Case 2: $a_1(D)\neq0$.}

By Proposition \ref{prop:structure over D}, we can further require cocycle $f$ in the form \eqref{eq:forms1}.
If $a_1(d)=0$ for some $d$, by \eqref{eq:a1}
\[
0=\alpha(d)=\dfrac{c}{2}a_1(d)^2+\ell(d)=\ell(d).
\]
Therefore, $\ker a_1\subseteq\ker\ell$.  By lemma \ref{lem:linear fact} there exists
$s\in\mathbb F_p$ such that $\ell=sa_1$.
Consider the coboundary $\partial(se_2)(g)=(g-I)(se_2)$.
For every $d\in D$, we have
\[
\begin{aligned}
\partial(se_2)(d)
&=(d-I)(se_2)\\
&=s\bigl(a_1(d)e_1+e_2\bigr)-se_2\\
&=sa_1(d)e_1\\
&=\ell(d)e_1.
\end{aligned}
\]
We may therefore replace $f$ by
$f-\partial(se_2)$ and assume that
$\ell=0$.
 
 Therefore, for any class $[f]\in \hc(H,V)$, we can take our cocycle $f$ in the following form
 \[
  \alpha=
\begin{cases}
\dfrac{c}{2}a_1^2,
    & \text{if }p\text{ is odd},\\[6pt]
0,
    & \text{if }p=2,
\end{cases}
\qquad
\beta=\begin{cases}
ca_1
    & \text{if }p\text{ is odd},\\[6pt]
0,
    & \text{if }p=2,
\end{cases}
  \]
Hence, if $p=2$, then $f=0$ which implies $H^1_{\mathrm{loc}}(H,V)=0$.

Now suppose that $p$ is odd. 
If $c=0$, then $f=0$. Thus we may assume
$c\neq0$.

Again, consider the local triviality condition
$f(g_d)\in(g_d-I)V$.
If $a_2(d)=0$, the second row of $g_d-I$
is zero. Consequently, every vector in
$(g_d-I)V$ has zero $e_2$-coordinate.
It follows that
$\beta(d)=ca_1(d)=0$.
Since $c\neq0$, we obtain
$a_1(d)=0$.
Therefore,
$\ker a_2\subseteq\ker a_1$.
As $a_1\neq0$, by lemma \ref{lem:linear fact}
$a_2=\lambda a_1$ for some $\lambda\in\mathbb F_p^\times.$
This proves $[f]=0$ unless condition \eqref{eq:natural-exception} holds. 
And in this exceptional case, for every class $[f]\in \hc(H,V)$, its cocycle $f$ can be 
written as $f=cf_0$, where
\[
f_0(g)
=
\frac12a_1(g)^2e_1+a_1(g)e_2.
\]

Hence, we showed $\dim \hc(H,V)\leq 1$. To show $\dim \hc(H,V)=1$, we need to show that $f_0$ indeed represents
a nonzero generator
$H^1_{\mathrm{loc}}(H,V)$. Next, we will first show $[f_0]\in H^1_{\mathrm{loc}}(H,V)$ and then show $[f_0]\neq 0$.

One can check directly that $f_0$
satisfies the cocycle identity.
To show $[f_0]\in H^1_{\mathrm{loc}}(H,V)$, we need to verify condition \eqref{eq:cyclic-pointwise}
\[
f_0(g)\in(g-I)V
\qquad\text{for every }g\in H.
\]

Since $f_0(g)\in V^R=\langle e_1,e_2\rangle$,
we examine the image of $(g-I)V$.
If $a_1(g)=0$, then $f_0(g)=0\in(g-I)V$.
If $a_1(g)\neq0$, then $a_2(g)=\lambda a_1(g)\neq0$.
Notice that
\[
g-I=
\begin{pmatrix}
0&a_1(g)&g_{13}&\cdots\\
0&0&a_2(g)&\cdots\\
0&0&0&\cdots\\
\vdots&\vdots&\vdots&\ddots
\end{pmatrix}.
\]

In particular,
\[
(g-I)e_2=a_1(g)e_1,\qquad
(g-I)e_3=g_{13}e_1+a_2(g)e_2.
\]

Therefore,
\[
\begin{aligned}
(g-I)V
&\supseteq
\left\langle
a_1(g)e_1,\,
g_{13}e_1+a_2(g)e_2
\right\rangle\\
&=\left\langle
a_1(g)e_1,\,
a_2(g)e_2
\right\rangle\\
&=\langle e_1,e_2\rangle.
\end{aligned}
\]
Here we used $a_1(g)\neq0$ and
$a_2(g)\neq0$.
Consequently,
$f_0(g)\in(g-I)V$
for every $g\in H$, and hence
$[f_0]\in H^1_{\mathrm{loc}}(H,V)$.

We now prove that $[f_0]\neq0$.
Suppose, on the contrary, that $f_0$
is a coboundary. Then there exists
$v\in V$ such that
\[
f_0(g)=(\partial v)(g)=(g-I)v
\qquad\text{for every }g\in H.
\]
Since $a_1(r)=0$ for every $r\in R$,
we have
$f_0(r)=0$.
Thus $(r-I)v=0 $for every $r\in R$.
It follows that $v\in V^R=\langle e_1,e_2\rangle$.
Write
$v=xe_1+ye_2$.
Since $(g-I)e_1=0,$ and $
(g-I)e_2=a_1(g)e_1,$
we obtain 
$(\partial v)(g)=(g-I)v=ya_1(g)e_1\in\langle e_1\rangle$.
In particular, the coefficient of $e_2$
in $(\partial v)(g)$ is always zero.
On the other hand, $f_0(g)
=
\frac12a_1(g)^2e_1+a_1(g)e_2$,
whose $e_2$-coefficient is nonzero
for some $g\in H$, since $a_1\neq0$.
This is a contradiction. Therefore,
\[
[f_0]\neq0.
\]

Finally, define
\[
\varepsilon(g)
=
a_{13}(g)-\frac{\lambda}{2}a_1(g)^2.
\]
One can check $\varepsilon(gh)=\varepsilon(g)+\varepsilon(h)$ by definition. Since $e_1$ is invariant under $H$, we may view $\varepsilon e_1$ as element in $H^1(H,V)$. 
Moreover,
\[
\begin{aligned}
\varepsilon(g)e_1-(\partial e_3)(g)
&=
\left(
a_{13}(g)-\frac{\lambda}{2}a_1(g)^2
\right)e_1
-(g-I)e_3\\
&=
\left(
a_{13}(g)-\frac{\lambda}{2}a_1(g)^2
\right)e_1
-\left(
a_{13}(g)e_1+a_2(g)e_2
\right)\\
&=
-\frac{\lambda}{2}a_1(g)^2e_1
-\lambda a_1(g)e_2\\
&=-\lambda f_0(g).
\end{aligned}
\]
Therefore, $[\varepsilon e_1]=-\lambda[f_0]$.
Since $\lambda\neq0$, the class
$[\varepsilon e_1]$ is another generator
of $H^1_{\mathrm{loc}}(H,V)$.
\end{proof}

The following lemma is an easy fact from functional analysis. 

\begin{lemma}\label{lem:linear fact}
  Let $V$ be a $\F_p$-vector space and take $a,b \in \Hom(D,\F_p)$. If $\ker a\subset \ker b$, then $b=sa$ for some $s\in \F_p$.
\end{lemma}

\begin{corollary}\label{cor:cyclic-dual}
 For $m=2$, $\hc(H,V^\vee)=0$.
For $m\geq3$,  $\hc(H,V^\vee)$ is zero unless
\begin{equation}
p \text{ is odd }, \qquad a_{m-1}(D)\neq 0,\qquad a_{m-2}=\kappa a_{m-1},\text{ for some } \kappa\in\F_p^\times.
\end{equation}
In the exceptional case it has dimension one, generated by
\begin{equation}
f(g)=\eta(g)e_m^\vee,
\qquad
\eta(g)=a_{m-2,m}(g)-\tfrac\kappa2 a_{m-1}(g)^2.
\end{equation}
In particular, $\eta$ is a character and $e_m^\vee$ is invariant.
\end{corollary}
\begin{proof}
The case $m=2$ is immediate because $H$ is cyclic; hence assume
$m\ge3$.

Let $J\in\operatorname{GL}_m(\mathbb{F}_p)$ be the reversing permutation matrix:
\[
J=
\begin{pmatrix}
0 & 0 & \cdots & 0 & 1\\
0 & 0 & \cdots & 1 & 0\\
\vdots & \vdots & \iddots & \vdots & \vdots\\
0 & 1 & \cdots & 0 & 0\\
1 & 0 & \cdots & 0 & 0
\end{pmatrix}.
\]
Consider
\[
\Phi:H\longrightarrow H':=\Phi(H),
\qquad
g\longmapsto J(g^{-1})^{T}J.
\]
$\Phi$ is an isomorphism between $H$ and $H'$. Define
\[
  s: D\longrightarrow D'=s(D)
  \qquad
  (d_1,\ldots,d_{m-1})\longmapsto(-d_{m-1},\ldots,-d_1).
  \]
  If $H=\pi_m^{-1}(D)$, then $H'=\pi_m^{-1}(D')$.

For $\ell\in V^\vee$, the contragredient action is $(g\cdot\ell)(v)=\ell(g^{-1}v)$.
Representing $\ell$ as a column vector with respect to the dual basis $\{e_i^\vee\}$,
the action is
\[
g\cdot\ell=g^{-T}\ell.
\]
Let $W\cong\mathbb{F}_p^m$ be a vector space with basis
$w_1,w_2,\ldots,w_m$.
Representing element $w\in W$ as a column vector with respect to the basis
$\{w_i\}$, the action of $H'$ on $W$ is given by
\[
h\cdot w=hw,\qquad h\in H'.
\]

Define an isomorphism between vector spaces:
\[
T:V^\vee\longrightarrow W,
\qquad e_i^\vee\longmapsto w_{m+1-i}.
\]
Represent elements in $V^\vee$ and $W$ as column vectors with respect
to each basis. Then
\[
T(\ell)=J\ell\qquad\text{for }\ell\in V^\vee.
\]
We have
\[
\begin{aligned}
T(g\cdot\ell)
&=T(g^{-T}\ell)
=Jg^{-T}\ell\\
&=(Jg^{-T}J)(J\ell)\\
&=\Phi(g)\,T(\ell).
\end{aligned}
\]
Hence,
\[
H^1_{\mathrm{loc}}(H,V^\vee)
\cong H^1_{\mathrm{loc}}(H',W).
\]
Under above isomorphism,  a cocycle
\[
b:H'\longrightarrow W,
\qquad b\in Z^1(H',W),
\]
corresponds to a cocycle
\[
f:H\longrightarrow V^\vee,
\qquad f\in Z^1(H,V^\vee),
\]
defined by $f(g)=T^{-1}\bigl(b(\Phi(g))\bigr)$.
Writing everything in column coordinates with respect
to its corresponding basis, we obtain
\[f(g)=Jb\bigl(Jg^{-T}J\bigr).\]

Write
\[
g=
\begin{pmatrix}
1 & a_1(g) & a_{13}(g) &    & \cdots & \cdots & \cdots\\
0 & 1 & a_2(g) &    &\cdots & \cdots & \cdots\\
0 & 0 & 1 &   &\ddots & \vdots& \vdots\\
\vdots & \vdots &  \ddots&    & 1 & a_{m-2}(g) & a_{m-2,m}(g)\\
0 & 0 & \cdots &    &0 & 1 & a_{m-1}(g)\\
0 & 0 & \cdots &   &0 & 0 & 1
\end{pmatrix}.
\]
Then
\[
Jg^{-T}J=
{\setlength{\arraycolsep}{2.5pt}
\begin{pmatrix}
1 & -a_{m-1}(g) & a_{m-1}(g)a_{m-2}(g)-a_{m-2,m}(g) & \cdots & \cdots & \cdots\\
0 & 1 & -a_{m-2}(g) & \cdots & \cdots & \cdots\\
0 & 0 & 1 & \ddots & \vdots& \vdots\\
\vdots & \vdots & \ddots & 1 & -a_2(g) & a_1(g)a_2(g)-a_{13}(g)\\
0 & 0 & \cdots & 0 & 1 & -a_1(g)\\
0 & 0 & \cdots & 0 & 0 & 1
\end{pmatrix}}.
\]

Hence, by Theorem \ref{thm:cyclic-natural}, $H^1_{\mathrm{loc}}(H,V^\vee)=0$
unless $p$ is odd, $a_{m-1}(D)\neq 0$, and $
a_{m-2}=\kappa a_{m-1} $ for some $\kappa\in\mathbb{F}_p^\times$. 
In the exceptional case, $H^1_{\mathrm{loc}}(H,V^\vee)
\cong H^1_{\mathrm{loc}}(H',W)$
is one-dimensional.
The group $H^1_{\mathrm{loc}}(H',W)$ is generated
by the class of the cocycle
\[
b(h)=
\left(
a'_{13}(h)-\frac{\kappa}{2}a'_1(h)^2
\right)w_1,
\]
where, for $h=Jg^{-T}J$,
\[
\begin{aligned}
a'_{13}(h)
&=a'_{13}(Jg^{-T}J)=a_{m-1}(g)a_{m-2}(g)-a_{m-2,m}(g),\\
a'_1(h)
&=a'_1(Jg^{-T}J)=-a_{m-1}(g)\\
w_1&=T(e_m^\vee).
\end{aligned}
\]
The cocycle $b$ corresponds to a cocycle $f$ representing
a class in $H^1_{\mathrm{loc}}(H,V^\vee)$, where
\[
\begin{aligned}
f(g)
&=
\left[
\bigl(
a_{m-1}(g)a_{m-2}(g)-a_{m-2,m}(g)
\bigr)
-\frac{\kappa}{2}a_{m-1}(g)^2
\right]e_m^\vee\\
&=
\left(
\frac{\kappa}{2}a_{m-1}(g)^2
-a_{m-2,m}(g)
\right)e_m^\vee\\
&=-\eta(g)e_m^\vee.
\end{aligned}
\]
It is only different from the generator claimed in the corollary by a minus sign. 
\end{proof}

\section{Choosing the defining system}
\label{sec:preparation}

Assume from now on that every $\chi_i$ is nonzero and a defining system $\bar\rho:\GK\longrightarrow\overline{\un}_{n+1}$ exists for $(\chi_1,\cdots,\chi_n)$. For each $1\le r\leq n$, let $\operatorname{pr}_{n+1,r}:
\overline U_{n+1}(\mathbb F_p)
\longrightarrow U_r(\mathbb F_p)$
denote the natural homomorphism induced by
projection onto the upper-left $r\times r$
block. Put \[
  \rho_r: G_K\xrightarrow{\overline\rho}
\overline U_{n+1}(\mathbb F_p)
\xrightarrow{\operatorname{pr}_{n+1,r}}
U_r(\mathbb F_p)\]

\begin{figure}[htbp]
\centering
\begin{tikzpicture}[
  every node/.style={font=\small},
  entries/.style={
    matrix of math nodes,
    row sep=2.5mm,
    column sep=1.5mm,
    nodes={anchor=center,minimum width=8mm,minimum height=5mm,inner sep=1pt}
  }
]

\matrix (G) [entries,left delimiter=(,right delimiter=)] {
  1       & \chi_1 & *       & \cdots & *            & *           & * \\
  0       & 1      & \chi_2  & \cdots & *            & *           & * \\
  \vdots  & \ddots & \ddots  & \ddots & \vdots       & \vdots      & \vdots \\
  0       & \cdots & 0       & 1      & \chi_{m-1}   & *           & * \\
  0       & \cdots & \cdots & 0      & 1            & \chi_{m}  & * \\
  0       & \cdots & \cdots & \cdots & 0            & 1           & *\\
  0       & \cdots & \cdots & \cdots & 0            & 0           & 1 \\
};

\draw[line width=.6pt]
  ([xshift=-2.5pt,yshift=2.5pt]G-1-7.north west)
  rectangle
  ([xshift=2.5pt,yshift=-2.5pt]G-6-7.south east);
\draw[line width=.6pt]
  ([xshift=-2.5pt]G-1-7.south west)
  --
  ([xshift=2.5pt]G-1-7.south east);
\draw[line width=.6pt]
  ([xshift=-2.5pt]G-5-7.south west)
  --
  ([xshift=2.5pt]G-5-7.south east);

\draw[line width=.55pt]
  ([xshift=-2.5pt,yshift=2.5pt]G-1-1.north west)
  rectangle
  ([xshift=2.5pt,yshift=-2.5pt]G-5-5.south east);

\draw[decorate,decoration={brace,amplitude=4pt}]
  ([xshift=-2.5pt,yshift=8pt]G-1-1.north west)
  --
  ([xshift=2.5pt,yshift=8pt]G-1-5.north east)
  node[midway,above=7pt] {$U_m$};

\draw[decorate,decoration={brace,mirror,amplitude=4pt}]
  ([xshift=-3pt,yshift=-7pt]G-7-1.south west)
  --
  ([xshift=3pt,yshift=-7pt]G-7-6.south east)
  node[midway,below=7pt] {$U_n$};

\draw[decorate,decoration={brace,mirror,amplitude=4pt}]
  ([xshift=-3pt,yshift=-33pt]G-7-1.south west)
  --
  ([xshift=3pt,yshift=-33pt]G-7-7.south east)
  node[midway,below=7pt] {$U_{n+1}$};

\draw[decorate,decoration={brace,amplitude=3pt}]
  ([xshift=7mm,yshift=2pt]G-1-7.north east)
  --
  ([xshift=7mm,yshift=-2pt]G-1-7.south east)
  node[midway,right=5pt] {$Z$};

\draw[decorate,decoration={brace,amplitude=4pt}]
  ([xshift=17mm,yshift=2pt]G-1-7.north east)
  --
  ([xshift=17mm,yshift=-2pt]G-5-7.south east)
  node[midway,right=5pt] {$M$};

\draw[decorate,decoration={brace,amplitude=4pt}]
  ([xshift=29mm,yshift=2pt]G-1-7.north east)
  --
  ([xshift=29mm,yshift=-2pt]G-6-7.south east)
  node[midway,right=5pt] {$N$};

\end{tikzpicture}
\caption{Illustration of the modules $Z$, $M$, and $N$ }
\label{fig:prefix-modules}
\end{figure}
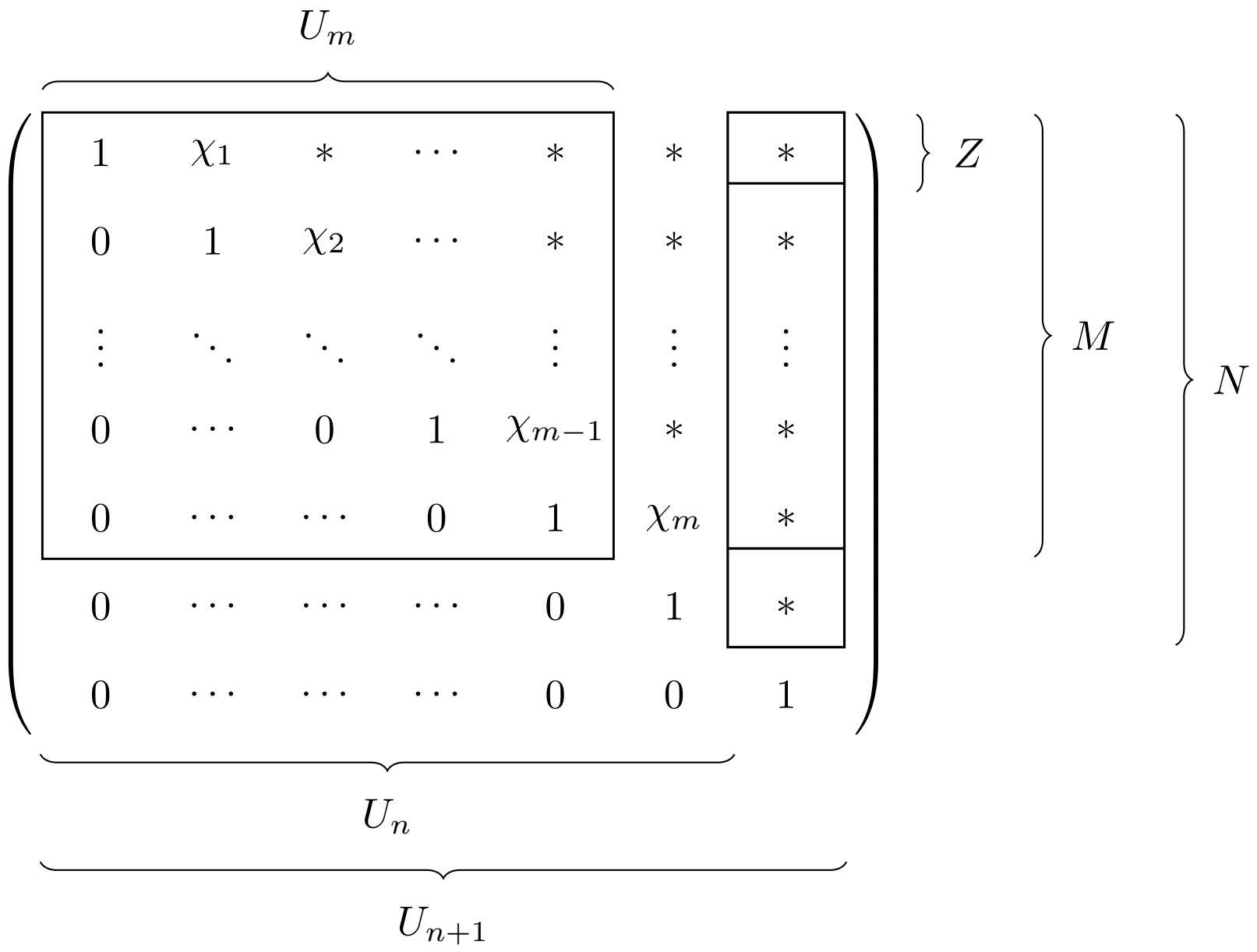

Put $m=n-1$.
For such a defining system,  let $M=\F_p^m$ a vector space with $G_K$ action given
by $\rho_m$, and let $N=\F_p^{m+1}$
be the vector space with $G_K$ action given $\rho_n$. There are exact sequences
\begin{equation}\label{eq:two-sequences}
0\longrightarrow Z\longrightarrow M\longrightarrow W\longrightarrow0,
\qquad
0\longrightarrow M\longrightarrow N\longrightarrow\F_p\longrightarrow0,
\end{equation}
where $Z=\F_p e_1$ and $W=M/Z$. Both $Z$ and the quotient
$N/M$ are trivial modules.
Intuitively, one can illustratethem as in figure \ref{fig:prefix-modules}. 

\begin{proposition}\label{prop:prepare}
Assume a defining system for $(\chi_1,\chi_2,\cdots,\chi_n)$ exists. Then we can choose a defining system for  $(\chi_1,\chi_2,\cdots,\chi_n)$ such that
\begin{equation}\label{eq:prepared}
\im\bigl(H^2(K,Z)\longrightarrow H^2(K,M)\bigr)
\cap\Sha^2(K,M)=0.
\end{equation}
\end{proposition}
\begin{remark}
  The proof looks tedious due to calculation of defining system. The idea of the proof is simple. 
  We try to modify the defining system such that $\Sha^1(K,M^\vee)=0$, then Poitou-Tate duality shows $ \Sha^2(K,M)=0$, which gives us desired results. By Lemma \ref{lem:sha-cyclic}, $\Sha^1(K,M^\vee)\xhookrightarrow{} \hc(H,M^\vee)$ where $H=\im\rho_m$. Corollary~\ref{cor:cyclic-dual} tells us $\hc(H,M^\vee)=0$ for most cases and for the exceptional case, $\hc(H,M^\vee)$ is generated by one explicitly cocycle $[f]$. If $[f]$ comes from $\Sha^1(K,W^\vee)$, one can use Lemma~\ref{lem:relative-PT} to show \eqref{eq:prepared}. Otherwise, one can modify the defining system such that $[f]$ is not in $\Sha^1(K,M^\vee)$, then again $ \Sha^1(K,M^\vee)=0$. However, to apply Corollary~\ref{cor:cyclic-dual}, one needs  $H=\pi_m^{-1}(\Delta_m)$. To check $H=\pi_m^{-1}(\Delta_m)$  needs tedious calculation, we put the verification into two lemmas following the proof.

Since most cases were reduced to $\Sha^1(K,M^\vee)=0$, the author wonder one may always choose a defining system such that $\Sha^1(K,M^\vee)=0$. However, the author can not show it in a simple purely cohomological way. 
\end{remark}

\begin{proof}

Let $\bar{\rho}:G_K\longrightarrow \bar{U}_{n+1}$
be a defining system for $(\chi_1,\chi_2,\ldots,\chi_n)$.
Recall that $\pi_r:U_r\longrightarrow \mathbb{F}_p^{r-1},
g\longmapsto
(g_{1,2},\ldots,g_{r-1,r})$
is the projection onto the next diagonal.
For a tuple $(\chi_1,\chi_2,\ldots,\chi_r):
G_K\longrightarrow \mathbb{F}_p^r$,
put $
\Delta_r
=
\operatorname{Im}(\chi_1,\chi_2,\ldots,\chi_{r-1})
\subseteq \mathbb{F}_p^{r-1}$.
Define
\[
B=
\left\{
g\in\bar{U}_{n+1}:
\pi_{n+1}(g)\in\Delta_{n+1}
\right\}.
\]

In general, $\operatorname{Im}\bar{\rho}\subseteq B$.
However, Proposition~\ref{prop:properize-simple} allows us to modify the
defining system such that $\operatorname{Im}\bar{\rho}=B$.
Hence, from now on, we may assume that
the defining system $\bar{\rho}$ is surjective onto $B$.

If $\mu_p\not\subset K$, Lemma~\ref{lem:cyclotomic} gives
$\Sha^2(K,M)=0$, so \eqref{eq:prepared} holds. Henceforth
assume $\mu_p\subset K$ and fix an identification
$\mu_p\simeq\F_p$. Cartier and linear duals now agree.

Let $m=n-1$ and put $H=\im\rho_m$. Then $G_K\twoheadrightarrow H$ and the action of $G_K$ on $M$ factor throgh $H$. We have the inflation map,
\begin{equation}\label{eq:inflat}
  H^1(H,M^\vee) \xhookrightarrow{} H^1(G_K, M^\vee)
\end{equation}

By Lemma \ref{lem:full-prefix-image}, we have $H=\pi_m^{-1}(\Delta_m)$. Hence, we can use
 Corollary~\ref{cor:cyclic-dual}. Together with Lemma~\ref{lem:sha-cyclic}, $\Sha^1(K,M^\vee)=0$
unless $m\geq3$, $p$ is odd, and $\chi_{m-2}=\kappa\chi_{m-1}$, $\kappa\in\F_p^\times$.
When $\Sha^1(K,M^\vee)=0$, Poitou-Tate duality \eqref{eq:PT} proves the desired
statement. In the exceptional case, set
\begin{equation}\label{eq:eta-GK}
\eta=a_{m-2,m}-\tfrac\kappa2 \chi_{m-1}^2,
 f=\eta e_m^\vee.
\end{equation}
By \eqref{eq:inflat}, we can also view $[f]$ as a nontrivial class in $H^1(K,M^\vee)$.  The arithmetic group
$\Sha^1(K,M^\vee)$ is either zero or generated by
$[f]$. If $[f]$ is not locally zero everywhere, then $\Sha^1(K,M^\vee)$
is zero and we are done. We may thus assume
\begin{equation}\label{eq:f-in-sha}
\Sha^1(K,M^\vee)=\F_p[f].
\end{equation}

Dualize the second sequence in \eqref{eq:two-sequences}:
\[
0\longrightarrow\F_p e_{m+1}^\vee\longrightarrow
N^\vee\longrightarrow M^\vee\longrightarrow0.
\]
Write the action of $G_K$ on $N$ as
\[
R_N(g)=\begin{pmatrix} A(g)&u(g)\\0&1\end{pmatrix},
\qquad u_m(g)=\chi_m(g).
\]
Lift $f(g)$ to the cochain $\tilde{f}(g)=\eta(g)e_m^\vee$ in $\mathcal{C}^1(G_K,N^\vee)$. Write $e_m^\vee=(0,\cdots,0,1,0)^T$. By direct matrix multiplication,
\[
\begin{aligned}
R_N(g)^{-T}e_m^\vee
&=
\begin{pmatrix}
1&0&\cdots&0&0\\
*&1&\cdots&0&0\\
\vdots&&\ddots&\vdots&\vdots\\
*&*&\cdots&1&0\\
*&*&\cdots&-\chi_m(g)&1
\end{pmatrix}
\begin{pmatrix}
0\\
\vdots\\
0\\
1\\
0
\end{pmatrix}=
\begin{pmatrix}
0\\
\vdots\\
0\\
1\\
-\chi_m(g)
\end{pmatrix}\\[6pt]
&=e_m^\vee-\chi_m(g)e_{m+1}^\vee.
\end{aligned}
\]
Hence,
\begin{align*}
  \partial\widetilde f(g,h)
&= g\cdot \tilde{f}(h)-\tilde{f}(gh)+\tilde{f}(g)\\ &
=R_N(g)^{-T}\eta(h)e^\vee_m-\eta(gh)e^\vee_m+\eta(g)e^\vee_m \\ 
&= \eta(h)e_m^\vee-\eta(h)\chi_m(g)e_{m+1}^\vee-\eta(gh)e^\vee_m+\eta(g)e^\vee_m\\ 
&=-\chi_m(g)\eta(h)e_{m+1}^\vee,
\end{align*}
Let $\delta$ be the connecting map $H^1(K,M^\vee)\to H^2(K,\F_pe^\vee_{m+1})$ induced by the second exact sequence of \eqref{eq:two-sequences}. Then, above calculation shows
\[
\delta[f]=[-\chi_m\cup\eta].\]
Since $[f]$ is locally zero, this connecting class $\delta[f]$ belongs to
$\Sha^2(K,\F_p)$ and is zero by Lemma~\ref{lem:scalar-hasse}. Hence, $\eta\cup\chi_m=0$.
There is a continuous scalar $1$-cochain $h$ such that
\begin{equation}
\partial h=-\eta\cup\chi_m.
\end{equation}

For any $t\in\F_p$, make the simultaneous change to the following two entries of the defining system $\bar{\rho}:G_K\to \bar{U}_{n+1}$,
\begin{equation}\label{eq:exceptional-twist}
a_{1,m}\longmapsto a_{1,m}+t\eta,
\qquad
a_{1,m+1}\longmapsto a_{1,m+1}+th.
\end{equation}
It gives another defining system for the characters $(\chi_1,\cdots, \chi_n)$, denoted as $\bar{\rho}'$. Let $M'$ denote the module $M$ equiped with the new action given by $  \rho_m': G_K\xrightarrow{\overline\rho'}
\overline U_n(\mathbb F_p)
\xrightarrow{\operatorname{pr}_{n,m}}
U_m(\mathbb F_p)$.

 Let $H'=\im \rho_m'$. 
Again,  the issue to apply Corollary~\ref{cor:cyclic-dual} is requiring  $H'=\pi_m^{-1}(\Delta_m)$. However, the equality fails for the new defining system when $m=3$.  

\smallskip
\noindent\emph{The case $m=3$.}

Take $t=-1$. By \eqref{eq:eta-GK}, the action on $M'$ of $G_K$ for the new definig system is given by
\begin{equation}
\begin{aligned}
G_K&\twoheadrightarrow H' \longrightarrow U_3(\F_p)\\
g&\longmapsto
\begin{pmatrix}
1&\kappa\chi_{m-1}(g)&\frac\kappa2 \chi_{m-1}(g)^2\\
0&1&\chi_{m-1}(g)\\
0&0&1
\end{pmatrix}.
\end{aligned}
\end{equation}
The displayed map only depends on the additive
parameter $\chi_{m-1}(g)\in\F_p$ and  its image $H'$ is cyclic of order $p$.
For a cyclic group, $\hc$ is zero by definition.
Lemma~\ref{lem:sha-cyclic} gives $\Sha^1(K,M'^\vee)=0$
 and Poitou-Tate duality proves desired statement
\eqref{eq:prepared}. 

\smallskip
\noindent\emph{The case $m\geq4$.}

 Before the modification \eqref{eq:exceptional-twist} of the defining system $\bar{\rho}$, assume the cocycle $f_W=\eta e_m^\vee\in Z^1(K,W^\vee)$ maps to cocyle $f$. If $[f_W]\in\Sha^1(K,W^\vee)$, then the map
$\Sha^1(K,W^\vee)\to\Sha^1(K,M^\vee)\cong \F_p[f]$ is surjective by
\eqref{eq:f-in-sha}. Lemma~\ref{lem:relative-PT} proves
\eqref{eq:prepared} without any further modification.

Suppose instead that $[f_W]$ has nonzero localization at a
place $v_0$. Write the action of $M$ by $\rho_m: G_K\to U_m(\F_p)$,
\[
\rho_m(g)=\begin{pmatrix}1&r(g)\\0&B(g)\end{pmatrix}.
\]
Then the action of the vector space $W$ is given by $g\cdot w=B(g)w$ for $w\in W, g\in G_K$. 
For the dual sequence
\[
0\longrightarrow W^\vee\longrightarrow M^\vee
\longrightarrow\F_p\longrightarrow0,
\]
the connecting image of $1\in H^0(K,\F_p)$ is represented by
\begin{equation}\label{eq:gamma}
\gamma(g)=-B(g)^{-T}r(g)^T\in W^\vee.
\end{equation}
By local exactness, the kernel of
$H^1(K_{v_0},W^\vee)\to H^1(K_{v_0},M^\vee)$ is the
span of $[\gamma]_{v_0}$. Since $[f]_{v_0}=0$ but
$[f_W]_{v_0}\ne0$, there is $\lambda\in\F_p^\times$ with
\begin{equation}
[\gamma]_{v_0}=\lambda[f_W]_{v_0}.
\end{equation}
Now, modify the defining system under \eqref{eq:exceptional-twist} by taking $t=\lambda$. Since the modification \eqref{eq:exceptional-twist} only change the first row, though the action on $M$ changed,  the action on $W$ remains the same and still given by $B(g)$. Since $\eta= =a_{m-2,m}-\tfrac\kappa2 \chi_{m-1}^2$ and $a_{m-2,m}$ is not in the first row as $m\geq 4$, the character $\eta$ remains the same as well after the modification  \eqref{eq:exceptional-twist}. Hence, we still denote  $f=\eta e^\vee_m$ as cocycle in  $ Z^1(K,W^\vee)$ and denote $f'=\eta e^\vee_m$ as cocyle in $Z^1(K,M'^\vee)$ after the modification of the defining system by \eqref{eq:exceptional-twist}.

After modification \eqref{eq:exceptional-twist}, by \eqref{eq:gamma}, the connecting image of $1\in H^0(K,\F_p)$ is $\gamma' = \gamma-\lambda f_W$ now. Therefore,  $[\gamma']_{v_0}=0$, so the map $H^1(K_{v_0},W^\vee)\longrightarrow H^1(K_{v_0},M'^\vee)$ is injective now. The image $[f']_{v_0}$ of $[f_W]_{v_0}$ is therefore nonzero.

By the Lemma \ref{lem:exceptional-twist} below, the new image $H'=\im\rho_m'$ satisfies $H'=\pi^{-1}_m(\Delta_m)$ when $m\geq 4$. We can use Corollary~\ref{cor:cyclic-dual} and it tells us the cocycle
$f'=\eta e_m^\vee$ is the canonical exceptional cocycle.
By Lemma~\ref{lem:sha-cyclic}, any possible arithmetic $\Sha^1$ is contained in the line generated by $[f']$. Since this line is detected at $v_0$, one has
$\Sha^1(K,M'^\vee)=0$, and Poitou-Tate duality \eqref{eq:PT} proves desire statement
\eqref{eq:prepared}.  This completes all cases.
\end{proof}

  \begin{lemma}
\label{lem:full-prefix-image}
Let $\Delta=\operatorname{im}(\chi_1,\ldots,\chi_n)
\subseteq \mathbb F_p^n$,
and put $B=\left\{
g\in\overline U_{n+1}(\mathbb F_p):
\pi_{n+1}(g)\in\Delta
\right\}$.
Suppose that $
\bar\rho:G_K\twoheadrightarrow B$  
is surjective. For $2\le r\le n$, let $\rho_r:G_K\longrightarrow U_r(\mathbb F_p)$
be the upper-left $r\times r$ block of $\bar\rho$.
Then
\[
\operatorname{im}\rho_r
=
\pi_r^{-1}(\Delta_r),
\]
where $\Delta_r
=
\operatorname{im}(\chi_1,\ldots,\chi_{r-1})$.
\end{lemma}

\begin{proof}
Consider the composition $G_K \xrightarrow{\rho_r} U_r(\mathbb F_p)
\xrightarrow{\pi_r} \Delta_r$.
By definition, we have $\operatorname{im}\rho_r\subseteq \pi_r^{-1}(\Delta_r)$.

For the reverse inclusion, take $A\in \pi_r^{-1}(\Delta_r)$.
Write $\pi_r(A)=(a_1,\ldots,a_{r-1})\in\Delta_r$.
Since the natural projection $\Delta\twoheadrightarrow\Delta_r$
is surjective, there exists $\delta=(a_1,\ldots,a_{r-1},y_r,\ldots,y_n)
\in\Delta$.

We now construct an element $\overline A\in\overline U_{n+1}(\mathbb F_p)$
whose upper-left \(r\times r\) block is \(A\) and
whose image under \(\pi_{n+1}\) is \(\delta\).
Indeed, 
\[
\widetilde A=
\left(
\begin{array}{c|ccccc}
A &
\begin{matrix}
*\\
\vdots\\
y_r
\end{matrix}
& * & * & \cdots & *\\
\hline
0 & 1 & y_{r+1} & 0 & \cdots & 0\\
0 & 0 & 1 & y_{r+2} & \cdots & 0\\
\vdots & \vdots & \vdots & \ddots & \ddots & \vdots\\
0 & 0 & 0 & \cdots & 1 & y_n\\
0 & 0 & 0 & \cdots & 0 & 1
\end{array}
\right)
\in \bar{U}_{n+1}(\mathbb F_p).
\]

By construction, $\pi_{n+1}(\overline A)
=(a_1,\ldots,a_{r-1},y_r,\ldots,y_n)
=\delta\in\Delta.$
Hence \(\overline A\in B\).
Since \(\overline\rho:G_K\twoheadrightarrow B\)
is surjective, there exists \(\sigma\in G_K\) such that
$\overline\rho(\sigma)=\overline A$, which gives
$\rho_r(\sigma)=A$.
Therefore, $\pi_r^{-1}(\Delta_r)
\subseteq \operatorname{im}\rho_r$. Thus, $\operatorname{im}\rho_r=\pi_r^{-1}(\Delta_r)$.
\end{proof}

\begin{lemma}\label{lem:exceptional-twist}
Under the same setup as in the case \(m\geq 4\) in the
proof of Proposition~5.1, let $
H=\pi_m^{-1}(\Delta_m)$.
Then the first operation of modification \eqref{eq:exceptional-twist} gives an
automorphism of \(H\).

In particular, if the original defining system satisfies
 $\operatorname{im}\rho_m=\pi_m^{-1}(\Delta_m)$,
then the new defining system after modification by \eqref{eq:exceptional-twist}
also satisfies $\operatorname{im}\rho_m'=\pi_m^{-1}(\Delta_m)$.
\end{lemma}

\begin{proof}
The change in the first equation of \eqref{eq:exceptional-twist} is equivalent
to changing \(x\in H\) by
\[
x\longmapsto x(I_m+t\eta(x)E_{1,m}).
\]
Define \(\varphi_t:H\to H\) by $\varphi_t(x)=x(I_m+t\eta(x)E_{1,m})$.

Notice that \(I_m+\lambda E_{1,m}\) lies in the center
of \(H\) for any \(\lambda\in\mathbb F_p\).
Then
\begin{align*}
\varphi_t(x)\varphi_t(y)
&=x(I_m+t\eta(x)E_{1,m})
  y(I_m+t\eta(y)E_{1,m})\\
&=xy\bigl(I_m+t(\eta(x)+\eta(y))E_{1,m}\bigr)\\
&=xy(I_m+t\eta(xy)E_{1,m})\\
&=\varphi_t(xy).
\end{align*}
 Hence \(\varphi_t\) is a group
homomorphism.

When \(m\geq 4\), the modification \(\varphi_t\)
does not change \(a_{m-2,m}\) or \(\chi_{m-1}\),
and hence does not change $\eta=a_{m-2,m}-\frac{k}{2}\chi_{m-1}^2$.
Thus $\eta\circ\varphi_t=\eta$.
We have
\begin{align*}
\varphi_t\circ\varphi_s(x)
&=\varphi_t\bigl(x(I_m+s\eta(x)E_{1,m})\bigr)\\
&=x(I_m+s\eta(x)E_{1,m})
   (I_m+t\eta(x)E_{1,m})\\
&=\varphi_{t+s}(x).
\end{align*}
In particular, $\varphi_t\circ\varphi_{-t}
=\varphi_0=\operatorname{id}_H$.
Hence \(\varphi_t\) is an automorphism of \(H\).

Consequently, if \(\operatorname{im}\rho_m=H\), then $
\operatorname{im}\rho_m'
=\varphi_t(\operatorname{im}\rho_m)
=\varphi_t(H)
=H.$
\end{proof}

\section{Modify \texorpdfstring{$a_{1,n}$}{a1,n} and the final column}

We will modify the entry $a_{1,n}$ and the final column of the defining system so that the Massey product vanishes. 

\subsection{Adding new ramification}

Let $G_{K,S}$ denote the Galois group of the maximal extension
of $K$ unramified outside a finite set $S$ containing the
archimedean places.

\begin{lemma}\label{lem:approximation}
Let \(S\) be a finite set of places of \(K\) containing
all archimedean places and all places above \(p\).
Let $0\neq a\in H^1(G_{K,S},\mathbb F_p)$.
Then there exists a finite set \(T\) of finite places,
disjoint from \(S\), such that \(a_q\neq 0\) for every
\(q\in T\), and the natural localization map
\begin{equation}
H^1(G_{K,S\cup T},\F_p)\longrightarrow
\prod_{v\in S}H^1(K_v,\F_p)
\end{equation}
is surjective.
\end{lemma}

\begin{proof}

The group $H^1(G_{K,S},\mu_p)$ is finite.
For each nonzero element
$b_i\in H^1(G_{K,S},\mu_p)$,
by the lemma \ref{lem:koly tech}, we can choose a prime
$q_i\notin S$ such that $(b_i)_{q_i}\neq 0$ and$a_{q_i}\neq 0$.
Let $T=\{q_i\}.$
Then the localization map
\[
H^1(G_{K,S},\mu_p)
\longrightarrow
\prod_{q\in T}H^1(K_q,\mu_p)
\]
is injective.

Let $U=S\cup T$.
For each $q\in U$, local Tate duality gives a perfect
pairing
\[
\langle\ ,\ \rangle_q:
H^1(K_q,\mathbb F_p)
\times H^1(K_q,\mu_p)
\longrightarrow
\mathbb Q_p/\mathbb Z_p.
\]
Consequently, we obtain a perfect pairing
\[
\langle\ ,\ \rangle_U:
\prod_{q\in U}H^1(K_q,\mathbb F_p)
\times
\prod_{q\in U}H^1(K_q,\mu_p)
\longrightarrow
\mathbb Q_p/\mathbb Z_p,
\]
defined by
\[
\langle x,y\rangle_U
=
\sum_{q\in U}\langle x_q,y_q\rangle_q.
\]

Put
\[
L_{\mathbb F_p}
=
\operatorname{im}\left(
H^1(G_{K,U},\mathbb F_p)
\xrightarrow{\operatorname{loc}_U}
\prod_{q\in U}H^1(K_q,\mathbb F_p)
\right)
\]
and
\[
L_{\mu_p}
=
\operatorname{im}\left(
H^1(G_{K,U},\mu_p)
\xrightarrow{\operatorname{loc}_U}
\prod_{q\in U}H^1(K_q,\mu_p)
\right).
\]
We claim that
\[
L_{\mathbb F_p}^{\perp}=L_{\mu_p}.
\]
Indeed, by the Poitou--Tate exact sequence
\cite[Theorem~8.6.10]{NeukirchSchmidtWingberg2008}, we have
\[
H^1(G_{K,U},\mathbb F_p)
\xrightarrow{\operatorname{loc}_U}
\prod_{q\in U}H^1(K_q,\mathbb F_p)
\xrightarrow{\theta}
H^1(G_{K,U},\mu_p)^\vee,
\]
where $\theta$ is explicitly given by
\[
\theta(x)(y)
=
\sum_{q\in U}
\left\langle
x_q,\operatorname{loc}_q(y)
\right\rangle_q
\]
for $x=(x_q)_{q\in U}
\in
\prod_{q\in U}H^1(K_q,\mathbb F_p),$ $
y\in H^1(G_{K,U},\mu_p)$.
By exactness,
\[
\begin{aligned}
L_{\mathbb F_p}
&=\ker\theta\\
&=
\left\{
x:
\theta(x)(y)=0
\text{ for every }
y\in H^1(G_{K,U},\mu_p)
\right\}\\
&=
\left\{
x:
\sum_{q\in U}
\left\langle
x_q,\operatorname{loc}_q(y)
\right\rangle_q=0
\text{ for every }
y\in H^1(G_{K,U},\mu_p)
\right\}\\
&=L_{\mu_p}^{\perp}.
\end{aligned}
\]
Since the local Tate pairing is perfect, taking
orthogonal complements gives $
L_{\mathbb F_p}^{\perp}
=
(L_{\mu_p}^{\perp})^{\perp}
=
L_{\mu_p}$,
as claimed.

Now consider the localization map
\[
f:
H^1(G_{K,U},\mathbb F_p)
\longrightarrow
\prod_{q\in S}H^1(K_q,\mathbb F_p).
\]
To prove that $f$ is surjective, it
suffices to show that $(\operatorname{im}f)^{\perp}=0$.
Take $y_S=(y_q)_{q\in S}
\in(\operatorname{im}f)^{\perp}.$ Extend $y_S$ by zero at the places in $T$, obtaining
\[
y=(y_S,0_T)
\in
\prod_{q\in U}H^1(K_q,\mu_p).
\]
For every $x\in L_{\mathbb F_p}$, we have $\langle x,y\rangle_U
=
\sum_{q\in S}\langle x_q,y_q\rangle_q
=0,$
because $y_S$ annihilates $\operatorname{im}f$.
Thus
\[
y\in L_{\mathbb F_p}^{\perp}=L_{\mu_p}.
\]
By the definition of $L_{\mu_p}$, there exists $\beta\in H^1(G_{K,U},\mu_p)$
such that $\operatorname{loc}_U(\beta)=y$.
In particular, $\operatorname{loc}_q(\beta)=0 $ for $ q\in T$.
Therefore $\beta$ comes by inflation from a class $\beta_0\in H^1(G_{K,S},\mu_p)$ and $\operatorname{loc}_q(\beta_0)=0 $ for $q\in T$.

On the other hand, by our construction, the map $H^1(G_{K,S},\mu_p)
\longrightarrow
\prod_{q\in T}H^1(K_q,\mu_p)$ 
is injective. We obtain $\beta_0=0$, and hence $\beta=0$.
Consequently, $y=\operatorname{loc}_U(\beta)=0$,
so $y_S=0$. Thus, $(\operatorname{im}f)^{\perp}=0$ and  $f$ is
surjective.
\end{proof}

\begin{remark}
  Set 
  \[
\begin{aligned}
\operatorname{loc}_T^S:\quad
&H^1(G_{K,S},\mu_p)
\longrightarrow
\bigoplus_{q\in T} H^1(K_q,\mu_p),\\[8pt]
\operatorname{loc}_T^{S\cup T}:\quad
&H^1(G_{K,S\cup T},\mu_p)
\longrightarrow
\bigoplus_{q\in T} H^1(K_q,\mu_p),\\[8pt]
\operatorname{loc}_S^{S\cup T}:\quad
&H^1(G_{K,S\cup T},\mu_p)
\longrightarrow
\bigoplus_{q\in S} H^1(K_q,\mu_p).
\end{aligned}
\]
 The proof can be summarized in the following way.
  \[
\begin{aligned}
\ker(\operatorname{loc}_T^S)=0
&\Longrightarrow
\ker(\operatorname{loc}_T^{S\cup T})=0\\[6pt]
&\Longrightarrow
\operatorname{loc}_S^{S\cup T}
\left(
\ker(\operatorname{loc}_T^{S\cup T})
\right)=0\\[6pt]
&\overset{\mathrm{PT}}{\Longrightarrow}
H^1(G_{K,S\cup T},\mathbb F_p)
\twoheadrightarrow
\prod_{v\in S}H^1(K_v,\mathbb F_p).
\end{aligned}
\]
\end{remark}

\begin{remark}
  By refining the choice of $T$ in the proof, we can futher require  $T $ 
  avoid any additional prescribed finite set of places and $\# T\leq \# H^1(G_{K,S},\mu_p) $.
\end{remark}

The proof of the following lemma is standard technique often used in
 Kolyvagin systems by Chebotarev density argument.

\begin{lemma}\label{lem:koly tech}
Let \(a\) be a nonzero element of \(H^1(G_{K,S},\mathbb F_p)\),
and let \(b\) be a nonzero element of
\(H^1(G_{K,S},\mu_p)\).
Then there are infinitely many places \(q\notin S\)
such that
\[
a_q\neq 0
\qquad\text{and}\qquad
b_q\neq 0.
\]
\end{lemma}

\begin{proof}
Put $F=K(\mu_p)$. It suffices to find infinitely many places of $F$
at which both restricted classes are nonzero. Indeed, if either class
vanishes at a place of $K$, its restriction vanishes at every place of
$F$ above it.

Write $a_F$ and $b_F$ for the restrictions to $G_F$. Since 
restriction followed by corestriction is multiplication by $[F:K]$,
which divides $p-1$, the restriction map is injective. $a_F$ and $b_F$ are both nonzero elements in
$H^1(G_F,\mathbb F_p)\cong \operatorname{Hom}(G_F,\mathbb F_p)$.
 Let $L/F$ be the extension
cut out by these two characters.They induce an injection
\[
  \iota\colon \Gal(L/F)\hookrightarrow \F_p^2,
  \qquad \sigma\longmapsto \bigl(a_F(\sigma),b_F(\sigma)\bigr).
\]
If the image is a line, any nonzero vector on it has both coordinates
nonzero. If it is the whole plane, it contains $(1,1)$. In either case
we obtain an element $\sigma\in\Gal(L/F)$ on which both characters $a_F(\sigma),b_F(\sigma)$
 are
nonzero.

Since $L/F$ is abelian, the Chebotarev density theorem gives infinitely
many places $w$ of $F$, away from $S$ and unramified in $L$, with
$\Frob_w=\sigma$. Both local characters $(a_F)_w$ and $(b_F)_w$ are nonzero at each such $w$,
as their values $(a_F)_w(\sigma),(b_F)_w(\sigma)$ on Frobenius are nonzero. 
The places $q$ of $K$ below
these $w$ therefore satisfy $a_q\ne0$ and $b_q\ne0$, and there are
infinitely many of them since only finitely many places lie above each $q$.
\end{proof}

\subsection{The proof of Theorem~\ref{thm:main}}

Take a defining system $\bar{\rho}:G_K\to \bar{U}_{n+1}$ for $(\chi_1,\chi_2,\cdots,\chi_{n})$ prepared by Proposition~\ref{prop:prepare},
and retain $m=n-1$, $Z$, $M$, $N$, and $W$ from
\eqref{eq:two-sequences}.  Recall we use $\rho_m$ and $\rho_n$ denote the action of $G_K$ on  $M$ and $N$ respectively. 
Consider the short exact sequence $0 \longrightarrow M
\longrightarrow N
\longrightarrow \mathbb F_p
\longrightarrow 0.$
We have the following exact sequence:
\[
H^1(G_K,N)
\longrightarrow H^1(G_K,\mathbb F_p)
\xrightarrow{\delta_N}
H^2(G_K,M).
\]

\begin{lemma}\label{lem:vanish1}
If $\xi:=\delta_N(\chi_n)=0$, then the Massey product $\langle \chi_1,\chi_2,\ldots,\chi_n\rangle$
vanishes.
\end{lemma}

\begin{proof}
The equality $\delta_N(\chi_n)=0$ means that we can lift
$\chi_n$ to a cocycle $f\in Z^1(G_K,N).$
Set
\[
\rho(g)=
\begin{pmatrix}
\rho_n(g) & f(g)\\
0 & 1
\end{pmatrix}
\in U_{n+1}(\mathbb F_p).
\]
This gives a continuous homomorphism $\rho:G_K\to U_{n+1}(\mathbb F_p)$
such that $\pi_{n+1}\circ\rho(g)
=
\bigl(
\chi_1(g),\chi_2(g),\ldots,\chi_n(g)
\bigr).$
Hence, $0\in\langle\chi_1,\chi_2,\ldots,\chi_n\rangle.$
\end{proof}

By the lemma, to show that the Massey product $\langle \chi_1,\chi_2,\ldots,\chi_n\rangle$
vanishes, we only need to modify the defining system
such that $\xi=\delta_N(\chi_n)$
vanishes.

\begin{lemma}\label{lem:xi-scalar}
The class $\xi$ belongs to the image of $H^2(K,Z)$ in
$H^2(K,M)$. More precisely, if
\[
\beta=\left[\sum_{r=2}^n a_{1,r}\cup a_{r,n+1}\right]
\in H^2(K,\F_p)=H^2(K,Z),
\]
then $\xi=i_*(\beta)$.
\end{lemma}

\begin{proof}

Consider the following commutative diagram of short exact sequences:
\begin{equation}
\begin{tikzcd}\label{eq:diagram1}
0 \arrow[r]
& Z \arrow[r] \arrow[d, "i"]
& N \arrow[r] \arrow[d, equal]
& N/Z \arrow[r] \arrow[d, "q"]
& 0 \\
0 \arrow[r]
& M \arrow[r]
& N \arrow[r]
& N/M \arrow[r]
& 0.
\end{tikzcd}
\end{equation}
For a defining system $\bar{\rho}$ for
$(\chi_1,\chi_2,\ldots,\chi_n)$, the cochain 
\[
  w(g)=(a_{2,n+1}(g), a_{3,n+1}(g),\cdots, a_{n,n+1}(g))^T\]
defines a cocycle in $Z^1(K,N/Z)$.
Moreover, its projection satisfies $q_*w(g)=\chi_n(g)$,
since $a_{n,n+1}(g)=\chi_n(g)$.

Let $w_0(g)= (0, a_{2,n+1}(g),\cdots, a_{n,n+1}(g))^T$
be a cochain in $C^1(K,N)$ lifting $w(g)$.
A direct calculation shows that
\[
\partial_N w_0(g,h)
=
\left(
\sum_{r=2}^{n}
a_{1,r}(g)a_{r,n+1}(h)
\right)e_1.
\]
By the definition of the connecting homomorphism $\delta_N':
H^1(K,N/Z)\longrightarrow H^2(K,Z)$,
we have $\delta_N'([w])=\beta.$

The diagram \eqref{eq:diagram1} of short exact sequences induces
the following commutative diagram:
\[
\begin{tikzcd}[column sep=large, row sep=large]
H^1(K,N/Z)
\arrow[r, "\delta_N'"]
\arrow[d, "q_*"']
&
H^2(K,Z)
\arrow[d, "i_*"]
\\
H^1(K,N/M)
\arrow[r, "\delta_N"']
&
H^2(K,M).
\end{tikzcd}
\]
Hence, $\xi=\delta_N(\chi_n)
=\delta_N(q_*[w])
=i_*\delta_N'([w])
=i_*(\beta).$
\end{proof}

Let $\bar{\rho}$ be a defining system for $(\chi_1,\chi_2,\cdots, \chi_n)$.
For a global character $t\in H^1(K,\F_p)$, change only the
last available entry of the first row of $\bar{\rho}$:
\begin{equation}\label{eq:far-row-twist}
a_{1,n}\longmapsto a_{1,n}+t.
\end{equation}
It gives a new defining system for  $(\chi_1,\chi_2,\cdots, \chi_n)$.
Under the change of the defining system, the action of $G_K$ on  $M$, $Z$, and $W$ remains unchanged.  The action of $G_K$ on $N$ was changed. We denote  $N_t$ as module $N\cong \F_p^n$ equiped with the new action.  Then the action of $G_K$ on quotient $N_t/Z=N/Z$ is unchanged.  The same calculation as Lemma \ref{lem:xi-scalar} shows
\begin{equation}\label{eq:xi-t}
\xi_t=\delta_{N_t}(\chi_n)=\xi+i_*(t\cup \chi_n)
=i_*(\beta+t\cup \chi_n).
\end{equation}
Our goal is to make a good choice $t$ such that $\xi_t=0$.

\begin{lemma}\label{lem:local-scalar-image}
Let $v$ be a place of $K$. If the localization $\chi_{1,v}\ne0$, the map 
\begin{equation}\label{eq:z to m}
  H^2(K_v,Z)\longrightarrow H^2(K_v,M)
\end{equation} 
is zero.
\end{lemma}

\begin{proof}
If $\mu_p\not\subset K_v$, then local Tate duality gives $
H^2(K_v,Z)
=
H^2(K_v,\mathbb F_p)
\cong
H^0(K_v,\mu_p)^\vee
=0.$
Thus, there is nothing to prove.
Now assume that $\mu_p\subset K_v$.

Let $Y=\mathbb F_p e_1\oplus\mathbb F_p e_2$
be a submodule of $M$. We have inclusions
\[
Z=\mathbb F_p e_1
\subseteq
Y=\mathbb F_p e_1\oplus\mathbb F_p e_2
\subseteq M
\]
of $G_K$-modules.
The map \eqref{eq:z to m}
is the composite
$ H^2(K_v,Z)
\rightarrow H^2(K_v,Y)
\rightarrow H^2(K_v,M)$.
We will show that the map $H^2(K_v,Z)\rightarrow H^2(K_v,Y)$
is zero whenever $\chi_{1,v}\neq 0$.

Consider the short exact sequence $0\rightarrow Z
\rightarrow Y
\rightarrow Y/Z
\rightarrow 0.$
The associated long exact sequence contains
\begin{equation}\label{eq:exact1}
  H^1(K_v,Y/Z)
\xrightarrow{\delta_Y}
H^2(K_v,Z)
\longrightarrow H^2(K_v,Y).
\end{equation}
Recall that $g e_1=e_1,$ $g e_2=e_2+\chi_1(g)e_1$.
Hence, the connecting homomorphism $\delta_Y$
is given by $\delta_Y(x)=\chi_{1,v}\cup x.$

If $\chi_{1,v}\neq 0$, then the connecting homomorphism
\[
\delta_Y:
H^1(K_v,Y/Z)\longrightarrow H^2(K_v,Z),
\qquad
x\longmapsto \chi_{1,v}\cup x,
\]
is nonzero, since the local Tate pairing is perfect.
Moreover, $H^2(K_v,\mathbb F_p)
\cong H^0(K_v,\mu_p)^\vee
\cong \mathbb F_p$
is one-dimensional. Therefore, $\delta_Y$ is surjective.
By exactness of \eqref{eq:exact1}
the map $H^2(K_v,Z)\rightarrow H^2(K_v,Y)$
is zero.
Consequently, the map \eqref{eq:z to m}
is also zero.
  
\end{proof}

\begin{lemma}\label{lem:um vanish}
Let $A$ be a finite discrete $G_K$-module, and let
$\xi\in H^2(G_K,A)$.
If $\xi$ is unramified at the non-archimedean place $v$,
then $
\xi_v=0$.
\end{lemma}

\begin{proof}
Since $\xi$ is unramified at $v$, its localization
$\xi_v$ lies in the image of the inflation map
$H^2(G_{K_v}/I_v,A^{I_v})
\to H^2(G_{K_v},A)$.
On the other hand, $
G_{K_v}/I_v\cong\widehat{\mathbb Z}$,
and the cohomological dimension of
$\widehat{\mathbb Z}$ is $1$ for finite
discrete torsion coefficients. Hence $
H^2(G_{K_v}/I_v,A^{I_v})=0$.
Consequently, $
\xi_v=0$.
\end{proof}

\begin{proposition}\label{prop:locally-zero-xi}
There is a global character $t$ such that $\xi_t$ in
\eqref{eq:xi-t} is locally zero at every place of $K$.
\end{proposition}

\begin{proof}
Choose a finite set $S$ containing the archimedean places,
the places above $p$, all places where the defining-system
representation $\bar{\rho}:G_K\longrightarrow\overline{U}_{n+1}(\mathbb F_p)$
is ramified, and all places where $\beta$ has nonzero
localization.
Such a set is finite. Indeed, by the definition of
continuous cohomology, $
H^2(G_K,\mathbb F_p)
=
\varinjlim_{L/K}
H^2(\operatorname{Gal}(L/K),\mathbb F_p)$,
where $L/K$ runs through finite Galois extensions.
Hence $\beta$ comes from $H^2(\operatorname{Gal}(L/K),\mathbb F_p)$
for some finite Galois extension $L/K$.
Since only finitely many places ramify in $L/K$,
lemma \ref{lem:um vanish} implies
that $\beta$ has nonzero localization at only
finitely many places.

We prescribe a local character $t_v\in H^1(K_v,\mathbb F_p)$
for each $v\in S$, as follows.

\begin{itemize}
    \item If $\chi_{1,v}\neq 0$, set $t_v=0$.

    \item If $\chi_{n,v}=0$, set $t_v=0$.

    \item If $\chi_{1,v}=0$, $\chi_{n,v}\neq 0$,
    and $\mu_p\not\subset K_v$, set $t_v=0$.

    \item If $\chi_{1,v}=0$, $\chi_{n,v}\neq 0$,
    and $\mu_p\subset K_v$, consider the cup-product map
    \[
    H^1(K_v,\mathbb F_p)
    \longrightarrow H^2(K_v,\mathbb F_p),
    \qquad
    \alpha\longmapsto\alpha\cup\chi_{n,v}.
    \]
    This map is surjective, since the local Tate pairing
    is perfect, $\chi_{n,v}\neq 0$, and
    $H^2(K_v,\mathbb F_p)$ is one-dimensional.
    Choose $t_v$ such that
    \[
    \beta_v+t_v\cup\chi_{n,v}=0.
    \]
\end{itemize}

Apply Lemma \ref{lem:approximation} with
$a=\chi_1$. It gives a finite set of primes
$T$, disjoint from $S$, such that  $\chi_{1,v}\neq 0$  for every $v\in T$
and $H^1(G_{K,S\cup T},\mathbb F_p)
\to
\prod_{v\in S}H^1(K_v,\mathbb F_p)$
is surjective.
Consequently, there exists a global character $t\in H^1(G_{K,S\cup T},\mathbb F_p)$
whose localization at every $v\in S$ is the prescribed
character $t_v$.

We claim that $
\xi_t\in\Sha^2(K,M)$.
Indeed, we verify that $\xi_{t,v}=0$ at every place $v$.

\begin{enumerate}
    \item[(i)] Suppose $v\in S$.

    \begin{itemize}
        \item If $\chi_{1,v}\neq 0$, lemma \ref{lem:local-scalar-image} implies $  \xi_{t,v}=0$.

        \item If $\chi_{n,v}=0$, then  $\xi_{t,v}
        =\delta_{N_t}(\chi_{n,v})
        =0$.

        \item If $\chi_{1,v}=0$, $\chi_{n,v}\neq 0$,
        and $\mu_p\not\subset K_v$, then $ H^2(K_v,\mathbb F_p)=0$. Hence $\xi_{t,v}=0.$

        \item If $\chi_{1,v}=0$, $\chi_{n,v}\neq 0$,
        and $\mu_p\subset K_v$, then, by the
        construction of $t_v$, we have $\beta_v+t_v\cup\chi_{n,v}=0.$ Consequently, $\xi_{t,v}=0.$

    \end{itemize}

    \item[(ii)] Suppose $v\in T$.

    By the construction of $T$, we have $\chi_{1,v}\neq 0.$
    Therefore, lemma \ref{lem:local-scalar-image} implies $\xi_{t,v}=0.$

    \item[(iii)] Suppose $v\notin S\cup T$.

    Since $\beta_v=0$, we have $ \xi_{t,v}
    =i_*\bigl(\beta_v+t_v\cup\chi_{n,v}\bigr)
    =i_*\bigl(t_v\cup\chi_{n,v}\bigr).$
    Since $t$ and $\chi_n$ are unramified outside
    $S\cup T$, lemma \ref{lem:um vanish} implies
    $t_v\cup\chi_{n,v}=0.$
    Thus $\xi_{t,v}=0.$
   
\end{enumerate}
\end{proof}

\begin{proof}[Proof of Theorem~\ref{thm:main}]
Choose a defining system. If one of characters $\chi_i$
is zero, use Lemma~\ref{lem:zero-entry}. Otherwise apply
Proposition~\ref{prop:prepare} to obtain a defining system
such that $\im\bigl(H^2(K,Z)\to H^2(K,M)\bigr)
\cap\Sha^2(K,M)=0$ holds.
Proposition~\ref{prop:locally-zero-xi} then supplies a modification of defining system for which
$\xi_t\in
\im\bigl(H^2(K,Z)\to H^2(K,M)\bigr)
\cap\Sha^2(K,M)$.
It follows that $\xi_t=0$.
\end{proof}

\clearpage
\theoremstyle{definition}
\newtheorem{example}[theorem]{Example}
\newcommand{\cs}{\operatorname{cs}}
\newcommand{\inv}{\operatorname{inv}}
\newcommand{\infla}{\operatorname{inf}}
\newcommand{\Q}{\mathbb{Q}}
\newcommand{\Z}{\mathbb{Z}}
\part*{Part II. Massey products with restricted ramification}

\section{Preliminary}

Let $S$ be a set of places of a number field $K$.  Suppose that a tuple
of characters has a defining system unramified outside $S$. The
vanishing theorem of Harpaz and Wittenberg \cite{HarpazWittenberg2023},
proved in Part~I as Theorem~\ref{thm:main}, gives a defining system
with value zero over $\GK$. Can we find one that is still unramified
outside $S$?

Let $K_S$ be the maximal Galois
extension of $K$ unramified outside $S$, and put $G_{K,S}=\Gal(K_S/K)$.
We allow $S$ to be infinite.  For the vanishing criteria below we assume
\begin{equation}\label{rr:eq:standing}
                 \mu_p\subseteq K,\qquad S_p\cup S_\infty\subseteq S.
\end{equation}
Here $S_p$ and $S_\infty$ denote the places above $p$ and the archimedean
places, respectively.

Every homomorphism $\bar{\rho}: G_{K,S}\to \bar{U}_{n+1}$
factors through $G_{K,B}$ for some finite set $B\subseteq S$.  Indeed, the
fixed field of its kernel $\ker\bar{\rho}$ is a finite extension of $K$ ramified at only finitely
many places and all ramified places are in $S$.  Under \eqref{rr:eq:standing}, we can include
$S_p\cup S_\infty$ in $B$. 
Hence, we can construct the defining system using finite-set duality even when the given $S$ is infinite.

The same argument as Lemma \ref{lem:zero-entry}, we may assume that each $\chi_j$ is nonzero in the proof of Theorem~\ref{rr:overview:thm:main}.

Next, we will prove analogues of lemmas as in Part~I. 
\subsection{Poitou--Tate duality}
For a finite $U\supseteq S_p\cup S_\infty$ and a finite $G_{K,U}$-module
$A$ of $p$-power order, define
\begin{equation}
\Sha^i_U(A)=\ker\!\left(
H^i(G_{K,U},A)\longrightarrow\prod_{v\in U}H^i(K_v,A)
\right).
\end{equation}
Thus a class belongs to $\Sha^i_U(A)$ if its restriction to every
$K_v$ for $v\in U$ is zero.  

Since we assume \eqref{rr:eq:standing} that $\mu_p\subset K$, as in Section \ref{sec:preliminaries}, we can identify the Cartier dual
$A^D=\Hom(A,\mu_p)$ with the linear dual
$A^\vee=\Hom_{\Fp}(A,\Fp)$.

In the rest, assume that $A$ is killed by $p$.  By \cite[Theorem 8.6.7]{NeukirchSchmidtWingberg2008},  Poitou--Tate duality supplies a perfect pairing
\begin{equation}\label{rr:eq:PT-duality}
       \Sha^2_U(A)\times\Sha^1_U(A^D)\longrightarrow\tfrac1p\Z/\Z,
\end{equation}
natural in $A$.

\begin{lemma}\label{rr:lem:sha-descent}
Let $B$ and $U$ be finite sets of places with
$S_p\cup S_\infty\subseteq B\subseteq U\subseteq S$, and let $A$ be
a finite $G_{K,B}$-module, viewed as a $G_{K,U}$-module by inflation.
Then we have  a natural injection
\[
  \Sha^1_U(A)\hookrightarrow\Sha^1_B(A).
\]
\end{lemma}
\begin{proof}
The lemma follows directly from the definition and the following commutative diagram.
\[
\begin{tikzcd}[column sep=large, row sep=large]
  H^1(G_{K,U}, A) \arrow[r]
    & \displaystyle\prod_{v\in U} H^i(K_v,A) \arrow[d] \\
  H^1(G_{K,B}, A) \arrow[r] \arrow[u, hook, "\mathrm{inf}"]
    & \displaystyle\prod_{v\in B} H^i(K_v,A).
\end{tikzcd}
\]
\end{proof}

\subsection{Conditions on the set of primes}
Next, we introduce the conditions on the set of primes $S$ that will be used in the subsequent analysis.

Lemma \ref{lem:scalar-hasse} shows that $\Sha^2(G_K,\Fp)=0$. In general, $\Sha^2_B(\F_p)\neq 0$.  
We hope to get an analogue of Lemma \ref{lem:scalar-hasse} that  $\Sha^2_U(\F_p)= 0$ 
for some larger set $U$ such that $B\subseteq U\subseteq S$. To do so, we need the condition $(\mathrm{D2})$ on the set of primes $S$.

The proof of  Lemma \ref{lem:approximation} is based on Lemma  \ref{lem:koly tech}. To get analogue of Lemma \ref{lem:approximation},
 we need the condition $(\mathrm{D1})$ on the set of primes $S$. One can see
that condition $(\mathrm{D1})$ are exactly abstracted from Lemma \ref{lem:koly tech}.

Let $S$ contain $S_p\cup S_\infty$. 

\begin{definition}
\label{rr:def:ranktwo}
\hfill
\begin{enumerate}
  \item[$(\mathrm{D1})$ ]  We say $S$ satisfies condition $(\mathrm{D1})$ 
  if for every finite set $B$ with $S_p\cup S_\infty\subseteq B\subseteq S$ and
   all nonzero $a,b$ in $ H^1(G_{K,B},\Fp)$, there exist infinitely many finite places $q\in S\setminus B$ satisfying
\begin{equation}\label{rr:eq:D1}
      a(\Frob_q)\ne0,\qquad b(\Frob_q)\ne0.
\end{equation}
\item[$(\mathrm{D2})$ ]  We say $S$ satisfies condition $(\mathrm{D2})$
  if for every finite set $B$ with $S_p\cup S_\infty\subseteq B\subseteq S$, all nonzero 
   $a, x$ linearly independent in $ H^1(G_{K,B},\Fp)$, there exist infinitely many finite places $q\in S\setminus B$ satisfying
\begin{equation}\label{rr:eq:D2}
       a(\Frob_q)=0,\qquad x(\Frob_q)\ne0.
\end{equation}
\item[$(\mathrm{Frob}_p)$] We say $S$ satisfies condition $(\mathrm{Frob}_p)$ if for
 every finite Galois $p$-extension $F/K$ and every conjugacy class $C\subseteq\Gal(F/K)$, 
 there exist infinitely many finite places $v\in S$ that are unramified in $F$ and satisfy $\Frob_v(F/K)\in C$.
\end{enumerate}
\end{definition}

For $a\in H^1(G_{K,B},\Fp)$ and $q\notin B$, then the value of the localization $a_q$ is determined by its value 
on $\Frob_q$.  In particular,$a(\Frob_q)\ne0$ if and only if $a_q\ne0$.

\begin{lemma}\label{rr:lem:frob-implies-detection}
If $S$ satisfies $(\mathrm{Frob}_p)$, then $S$ satisfies both
$(\mathrm{D1})$ and $(\mathrm{D2})$.
\end{lemma}

\begin{proof}
Fix a finite $B$ with $S_p\cup S_\infty\subseteq B\subseteq S$.
Given two characters $a,b\in H^1(G_{K,B},\Fp)$, consider the map
\[
  \phi:=(a,b)\colon G_{K,B}\longrightarrow \Fp^2,\qquad
  g\longmapsto \bigl(a(g),b(g)\bigr).
\]
Its kernel cuts out a finite abelian $p$-extension $F/K$, and its
image $\im\phi$ identifies with $\Gal(F/K)$. Since $\Gal(F/K)$ is abelian, each
element is its own conjugacy class. Thus condition $(\mathrm{Frob}_p)$ 
implies  that for each $(l,s)\in \im \phi$ there are infinitely many
 $q\in S\setminus B$ such that $ (a(\Frob_q),b(\Frob_q))=(l,s)$.

If $a$ and $b$ are linearly independent, the image is all of $\Fp^2$.
Choosing $(1,1)$ gives
\eqref{rr:eq:D1} for independent characters. Applying the same argument
to the independent pair $(a,x)$ and choosing $(0,1)$ gives
\eqref{rr:eq:D2}.

When $a$ and $b$ are nonzero
and proportional, write $b=\lambda a$ with $\lambda\in\Fp^\times$.
Choosing $(1,\lambda)$ gives \eqref{rr:eq:D1}.
\end{proof}

\begin{lemma}\label{rr:lem:densities}
Let $B$ be a finite set of places with $S_p\cup S_\infty\subseteq B\subseteq S$.
For nonzero characters $a,b\in H^1(G_{K,B},\Fp)$, the set of finite
places $q\notin B$ satisfying \eqref{rr:eq:D1} has Dirichlet density
\[
\begin{cases}
 (p-1)^2/p^2, & \text{if $a$ and $b$ are linearly independent},\\
 (p-1)/p,     & \text{if $a$ and $b$ are proportional}.
\end{cases}
\]
For linearly independent characters $a,x\in H^1(G_{K,B},\Fp)$, the
set of finite places $q\notin B$ satisfying \eqref{rr:eq:D2} has
Dirichlet density $(p-1)/p^2$.

Consequently, $S$ satisfies both $(\mathrm{D1})$ and $(\mathrm{D2})$
if its finite places have Dirichlet density $\delta(S)>1-(p-1)/p^2$.
\end{lemma}

\begin{proof}
Let $\phi:=(a,b)\colon G_{K,B}\to\Fp^2$. As in the proof of
Lemma~\ref{rr:lem:frob-implies-detection}, $\im\phi$ identifies with
the Galois group of the finite abelian extension cut out by $a$ and $b$.
The Chebotarev density theorem implies that for each $(l,s)\in\im\phi$,
 the density of set of places $q$ with $ (a(\Frob_q),b(\Frob_q))=(l,s)$ is $1/|\im\phi|$.  
 Since $B$ is finite set, omitting  places in $B$ does not affect these densities.

If $a$ and $b$ are independent, then $\im\phi=\Fp^2$. Condition
\eqref{rr:eq:D1} selects the pairs in $\Fp^\times\times\Fp^\times$,
so its density is $(p-1)^2/p^2$. For the independent pair $(a,x)$,
the image is again $\Fp^2$, but \eqref{rr:eq:D2} selects the pairs
in $\{0\}\times\Fp^\times$. Its density is thus $(p-1)/p^2$.

If $b=\lambda a$ with $\lambda\in\Fp^\times$, then $\im\phi$ is the line
$\{(t,\lambda t):t\in\Fp\}$. Exactly one point on this line has a
zero coordinate, namely the origin. The density for \eqref{rr:eq:D1}
is therefore $(p-1)/p$.

Let $P$ be any one of the sets of places just counted. In every case
$\delta(P)\ge (p-1)/p^2$. If $P\cap S$ were finite, removing it would
leave a subset of the complement of $S$ with the same density as $P$.
This would give $\delta(P)\le 1-\delta(S)$, contrary to the hypothesis.
Thus $P$ contains infinitely many places of $S\setminus B$, as required
for $(\mathrm{D1})$ and $(\mathrm{D2})$.
\end{proof}

The following is the analogue of Lemma~\ref{lem:approximation} for $G_{K,S}$.
Condition $(\mathrm{D1})$ allows us to choose the auxiliary primes in $S$.
\begin{lemma}\label{rr:lem:scalar-approx}
Assume (D1).  Let $T\subseteq S$ be finite and contain $S_p\cup
S_\infty$, and let $0\ne a\in H^1(G_{K,T},\Fp)$.  There is a finite set
$A'\subseteq S\setminus T$, with $a_q\ne0$ for every $q\in A'$, such that
\begin{equation}\label{rr:eq:approx-map}
H^1(G_{K,T\cup A'},\Fp)\longrightarrow
\prod_{v\in T}H^1(K_v,\Fp)
\end{equation}
is surjective.
\end{lemma}
\begin{proof}
The group $H^1(G_{K,T},\mu_p)$ is finite. Fix an identification
$\mu_p\simeq\Fp$. For each nonzero $b_i\in H^1(G_{K,T},\mu_p)=H^1(G_{K,T},\Fp)$, applying $(\mathrm{D1})$ to $a$ and $b_i$, we can
choose $q_i\in S\setminus T$ such that
$a_{q_i}\ne0$ and $(b_i)_{q_i}\ne0$. Put $A'=\{q_i\}$.
Then the localization map
\[
  H^1(G_{K,T},\mu_p)\longrightarrow\prod_{q\in A'}H^1(K_q,\mu_p)
\]
is injective.

Put $U=T\cup A'$. For each $v\in U$, local Tate duality gives a perfect
pairing between $H^1(K_v,\Fp)$ and $H^1(K_v,\mu_p)$. Summing these
pairings gives the perfect pairing
\[
  \prod_{v\in U}H^1(K_v,\Fp)\times\prod_{v\in U}H^1(K_v,\mu_p)
  \longrightarrow \mathbb Q_p/\mathbb Z_p,\qquad
  \langle x,y\rangle_U=\sum_{v\in U}\langle x_v,y_v\rangle_v.
\]
For $M=\Fp$ or $\mu_p$, let $L_M$ denote the image of $H^1(G_{K,U},M)$
under $\loc_U$. As shown in the proof of Lemma~\ref{lem:approximation},
$L_{\Fp}^{\perp}=L_{\mu_p}$ under this pairing.

Let $f$ denote the map in \eqref{rr:eq:approx-map}. It suffices to
show that $(\im f)^\perp=0$. Take $y_T\in(\im f)^\perp$ and extend
it by zero at $A'$ to obtain $y=(y_T,0_{A'})$. For every
$x\in L_{\Fp}$ we have
\[
  \langle x,y\rangle_U=\sum_{v\in T}\langle x_v,(y_T)_v\rangle_v=0,
\]
since the $T$-coordinates of $x$ lie in $\im f$. Thus
$y\in L_{\Fp}^{\perp}=L_{\mu_p}$, so $y=\loc_U(\beta)$ for some
$\beta\in H^1(G_{K,U},\mu_p)$.

At every $q\in A'$ we have $\beta_q=0$. Hence the character $\beta$
is unramified at all places in $A'$ and factors through $G_{K,T}$.
There exists $\beta_0\in H^1(G_{K,T},\mu_p) $ such that $\inf(\beta_0)=\beta$
and $(\beta_0)_q=\beta_q=0$ at every $q\in A'$. By the choice of $A'$, this forces
$\beta_0=0$. Thus $\beta=0$ and $y_T=0$, proving that $f$ is
surjective.
\end{proof}

Next we show an analogous to Lemma \ref{lem:scalar-hasse} $\Sha^2(G_K,\Fp)=0$. 
Though $\Sha^2_B(\F_p)$ may not be $ 0$, we can enlarge $B$ to a larger set $U$ such that $B\subseteq U\subseteq S$ and $\Sha^2_U(\F_p)= 0$.
We will require $U$ has extra properties so that it simplifies arguments in later sections.

\begin{lemma}
\label{rr:lem:initial-aux}
Assume $(\mathrm{D1})$ and $(\mathrm{D2})$.  Let
$S_p\cup S_\infty\subseteq B\subseteq S$ with $B$ finite, and let
$0\ne a\in H^1(G_{K,B},\Fp)$.  There exist a finite set
$A_0\subseteq S\setminus B$ and a finite place
$q_1\in S\setminus(B\cup A_0)$ with the following properties.
\begin{enumerate}
\item $a_q=0$ for every $q\in A_0$, and
\begin{equation}\label{rr:eq:detect-mod-a}
\ker\left(H^1(G_{K,B},\Fp)\longrightarrow
\prod_{q\in A_0}H^1(K_q,\Fp)\right)=\Fp a.
\end{equation}
\item $a_{q_1}\ne0$.
\item For $U=B\cup A_0\cup\{q_1\}$, one has
$\Sha^1_U(\Fp)=\Sha^2_U(\Fp)=0$.
\end{enumerate}
\end{lemma}
\begin{proof}
 For each
$x\in H^1(G_{K,B},\Fp)\setminus\Fp a$, the pair $(a,x)$ is linearly
independent, so $(\mathrm{D2})$ gives a prime $q_x\in S\setminus B$
with $a_{q_x}=0$ and $x_{q_x}\ne0$. Take $A_0$ to be the set of these
primes. It is finite since $H^1(G_{K,B},\Fp)$ is finite. The kernel of
localization at $A_0$ contains $\Fp a$, and every character $x$ outside line $\F_p a$
 is detected at its own $q_x$. This proves \eqref{rr:eq:detect-mod-a}.

One more prime suffices to detect the remaining line $\F_p a$. Apply $(\mathrm{D1})$
to $(a,a)$ to obtain a prime $q_1\in S\setminus B$ with $a_{q_1}\ne0$.
Since $a$ vanishes at every prime of $A_0$, we have $q_1\notin A_0$.
So by construction, for
$U=B\cup A_0\cup\{q_1\}$, the map
\begin{equation}\label{rr:eq:injective}
   H^1(G_{K,B},\Fp)\longrightarrow\prod_{q\in U\setminus B}H^1(K_q,\Fp)
\end{equation}
is injective.

By Lemma~\ref{rr:lem:sha-descent}, each $z\in\Sha^1_U(\Fp)$ descends
to a class $z_B\in\Sha^1_B(\Fp)$. Since $(z_B)_q=z_q=0$ for every
$q\in U\setminus B$, the injectivity of \eqref{rr:eq:injective} gives
$z_B=0$. Hence $\Sha^1_U(\Fp)=0$.
Finally, Poitou--Tate duality \eqref{rr:eq:PT-duality} shows $\Sha^2_U(\Fp)=0$ as well.
\end{proof}

\section{Choosing the defining system}

In this section we prove the analogue of Proposition~\ref{prop:prepare}
for restricted ramification. We show that one can choose a finite set of places $U$ with
$S_p\cup S_\infty\subseteq U\subseteq S$ and a defining system for which
\[
  \im\bigl(H^2(G_{K,U},Z)\longrightarrow H^2(G_{K,U},M)\bigr)
  \cap\Sha^2_U(M)=0.
\]

\subsection{}

Assume all $\chi_i$ are nonzero.
Let $\overline\rho:G_{K,S}\to\overline U_{n+1}$ be a defining
 system for 
$\ang{\chi_1,\ldots,\chi_n}$ over $G_{K,S}$.
Choose a finite $B\subseteq S$ containing $S_p\cup S_\infty$ such that
$\overline\rho$ factors through $G_{K,B}$. We still denote the induced map by
\[
\overline\rho:G_{K,B}\longrightarrow\overline U_{n+1}.
\]
As in Section~\ref{sec:preparation}, write $\rho_r$ for the upper-left
$r\times r$ block of $\overline\rho$ for $r\le n$. Let $N=\Fp^n$
with standard basis $e_1,\ldots,e_n$ and action $\rho_n$. Put $m=n-1$.
The first $m$ basis vectors span the submodule $M\simeq\Fp^m$, on
which the action is $\rho_m$. One can identify $N/M$ with the trivial
module $\Fp$. Put
\[
Z=\Fp e_1\subset M,\qquad W=M/Z,
\]
and write $i:Z\hookrightarrow M$ and $\pi:M\twoheadrightarrow W$ for
the resulting inclusion and quotient maps. The action on $Z$ is trivial.
As in \eqref{eq:two-sequences}, we have the exact sequences
\begin{equation}\label{eq:two exact sequence}
    0\longrightarrow Z\xrightarrow{i}M\xrightarrow{\pi}W\longrightarrow0,
  \qquad
  0\longrightarrow M\longrightarrow N\longrightarrow\Fp\longrightarrow0.
\end{equation}
The second gives the exact sequence
\[
  \cdots\longrightarrow H^1(G_{K,B},N)\longrightarrow H^1(G_{K,B},\Fp)
  \xrightarrow{\delta_N} H^2(G_{K,B},M)\longrightarrow\cdots .
\]
Put $\xi:=\delta_N(\chi_n)$. The following is the analogue of
Lemma~\ref{lem:vanish1}.

\begin{lemma}\label{lem:obs in part2}
If $\xi=0$, then $0\in\ang{\chi_1,\ldots,\chi_n}$ over $G_{K,B}$.
\end{lemma}

For the analogue of Lemma~\ref{lem:xi-scalar}, we give a proof that
does not require an explicit formula for the class $\beta$ that maps to $\xi$.

\begin{lemma}
The class $\xi$ belongs to the image of
$i_*:H^2(G_{K,B},Z)\to H^2(G_{K,B},M)$.
\end{lemma}
\begin{proof}
Quotienting by $Z$ gives the
commutative diagram with exact rows
\begin{equation}\label{rr:eq:modules}
  \begin{tikzcd}[column sep=large]
0 \arrow[r] & M \arrow[r] \arrow[d,"\pi"'] & N \arrow[r] \arrow[d]
  & \Fp \arrow[r] \arrow[d,equal] & 0\\
0 \arrow[r] & W=M/Z\arrow[r] & N/Z \arrow[r,"q"] & \Fp \arrow[r] & 0.
\end{tikzcd}
\end{equation}
By naturality of the connecting maps, we obtain the commutative diagram
\[
\begin{tikzcd}
  & H^1(G_{K,B},\Fp) \arrow[r,"\delta_N"] \arrow[d,equal]
  & H^2(G_{K,B},M) \arrow[d,"\pi_*"] \\
  H^1(G_{K,B},N/Z) \arrow[r,"q_*"]
  & H^1(G_{K,B},\Fp) \arrow[r,"\delta_{N/Z}"']
  & H^2(G_{K,B},W).
\end{tikzcd}
\]
In particular, $\delta_{N/Z}(\chi_n)=\pi_*\delta_N(\chi_n)=\pi_*\xi$.
The last column of $\overline\rho$ gives the cocycle
\[
  w(g)=\bigl(a_{2,n+1}(g),\ldots,a_{n,n+1}(g)\bigr)^T,
  \qquad w\in Z^1(G_{K,B},N/Z).
\]
Since $q(w(g))=a_{n,n+1}(g)=\chi_n(g)$, we have $q_*[w]=\chi_n$.
Exactness of the bottom row in cohomology gives
\[
                     \pi_*\xi=\delta_{N/Z}(\chi_n)=0\in H^2(G_{K,B},W).
\]
Finally, the exact sequence
\[
  H^2(G_{K,B},Z)\xrightarrow{i_*}H^2(G_{K,B},M)
  \xrightarrow{\pi_*}H^2(G_{K,B},W)
\]
shows that $\xi\in\ker\pi_*=\im i_*$.
\end{proof}

We next establish the analogue of Lemma~\ref{lem:relative-PT}.

\begin{lemma}\label{rr:lem:relative-PT}
Let $B$ be a finite set of places with $S_p\cup S_\infty\subseteq B\subseteq S$. Then Poitou--Tate duality
induces a canonical isomorphism
\begin{equation}\label{rr:eq:relative-PT}
\begin{aligned}
  &\im\!\left(H^2(G_{K,B},Z)\xrightarrow{i_*}H^2(G_{K,B},M)\right)
    \cap\Sha^2_B(M)\\
  &\qquad\cong
    \operatorname{coker}\!\left(\Sha^1_B(W^D)
      \xrightarrow{(\pi^D)_*}\Sha^1_B(M^D)\right)^\vee .
\end{aligned}
\end{equation}
In particular, the following conditions are equivalent.
\begin{enumerate}
\item The map $\Sha^1_B(W^D)\to\Sha^1_B(M^D)$ is surjective.
\item $\im\!\left(H^2(G_{K,B},Z)\xrightarrow{i_*}H^2(G_{K,B},M)\right)
       \cap\Sha^2_B(M)=0$.
\end{enumerate}
\end{lemma}
\begin{proof}
By the long exact sequence in cohomology, $\im(i_*)=\ker(\pi_*)$ in
$H^2(G_{K,B},M)$. Since $\pi_*$ commutes with localization, it follows that
\[
  \im(i_*)\cap\Sha^2_B(M)
  =\ker\!\left(\Sha^2_B(M)\xrightarrow{\pi_*}\Sha^2_B(W)\right).
\]
The perfect pairing \eqref{rr:eq:PT-duality} is functorial in the
coefficient module, so we have a commutative diagram
\[
\begin{tikzcd}[column sep=large]
  \Sha^2_B(M) \arrow[r,"\pi_*"] \arrow[d,"\sim"']
    & \Sha^2_B(W) \arrow[d,"\sim"] \\
  \Sha^1_B(M^D)^\vee \arrow[r,"{((\pi^D)_*)^\vee}"']
    & \Sha^1_B(W^D)^\vee .
\end{tikzcd}
\]
Thus $\pi_*$ on $\Sha^2_B$ is dual to
$(\pi^D)_*:\Sha^1_B(W^D)\to\Sha^1_B(M^D)$. Exactness of the dual
functor identifies the kernel of $\pi_*$ with the dual of the cokernel
of $(\pi^D)_*$, giving \eqref{rr:eq:relative-PT}. The kernel
 of $\pi_*$ vanishes
exactly when $(\pi^D)_*$ is surjective.
\end{proof}

We now describe the cokernel of the map in Lemma~\ref{rr:lem:relative-PT}(i),
\[
  \Sha^1_B(W^\vee)\longrightarrow\Sha^1_B(M^\vee),
\]
using the argument from the proof of Proposition~\ref{prop:prepare}.
Dualizing $0\to Z\to M\to W\to0$ in \eqref{eq:two exact sequence} gives
\begin{equation}\label{rr:eq:dual-sequence}
  0\longrightarrow W^\vee\xrightarrow{\pi^\vee}M^\vee
    \xrightarrow{i^\vee}\Fp\longrightarrow0.
\end{equation}
The associated long exact sequence contains
\[
  H^0(G_{K,B},\Fp)\xrightarrow{\delta}H^1(G_{K,B},W^\vee)
  \xrightarrow{(\pi^\vee)_*}H^1(G_{K,B},M^\vee)
  \xrightarrow{(i^\vee)_*}H^1(G_{K,B},\Fp).
\]
Set $\gamma=\delta(1)\in H^1(G_{K,B},W^\vee)$. Let
$\varepsilon:W^\vee\to\Fp$ be evaluation at the fixed vector $e_2+Z\in W$.
In the dual basis, $\varepsilon$ is projection onto the first coordinate.
It induces a map
\[
  \varepsilon_*:H^1(G_{K,B},W^\vee)\longrightarrow H^1(G_{K,B},\Fp).
\]
Write the action on $M$ in block form as
\[
  \rho_{n-1}(g)=\begin{pmatrix}1&r(g)\\0&B_W(g)\end{pmatrix}.
\]
As in \eqref{eq:gamma}, the cocycle representing $\gamma$ is given by
\[
  \gamma(g)=-B_W(g)^{-T}r(g)^T
  =-\begin{pmatrix}
    1&0&\cdots&0\\
    *&1&\ddots&\vdots\\
    \vdots&\ddots&\ddots&0\\
    *&\cdots&*&1
  \end{pmatrix}
  \begin{pmatrix}\chi_1(g)\\a_{1,3}(g)\\\vdots\\a_{1,n-1}(g)\end{pmatrix}
  =\begin{pmatrix}-\chi_1(g)\\ *\\ \vdots\\ *\end{pmatrix}\in W^\vee.
\]
Hence
\begin{equation}\label{rr:eq:pi-gamma}
  \varepsilon_*(\gamma)=-\chi_1.
\end{equation}

\begin{lemma}
Assume $\Sha^1_B(\Fp)=0$, and put
\[
  L_\gamma=\{f\in H^1(G_{K,B},W^\vee):
      f_v\in\Fp\gamma_v\text{ for every }v\in B\}.
\]
Then there is a natural isomorphism
\begin{equation}\label{rr:eq:Dgamma}
  \operatorname{coker}\!\left(\Sha^1_B(W^\vee)
       \xrightarrow{}\Sha^1_B(M^\vee)\right)
  \cong D_\gamma:=\frac{L_\gamma}{\Fp\gamma+\Sha^1_B(W^\vee)}.
\end{equation}
\end{lemma}
\begin{proof}
Let $b\in\Sha^1_B(M^\vee)$. Its image under $(i^\vee)_*$ belongs to
$\Sha^1_B(\Fp)=0$. By global exactness there is a lift
$f\in H^1(G_{K,B},W^\vee)$ with $(\pi^\vee)_*(f)=b$.
For every $v\in B$, localization gives $(\pi^\vee)_*(f_v)=b_v=0$.
Local exactness therefore gives $f_v\in\im\delta_v=\Fp\gamma_v$,
where $\delta_v$ is the local connecting map. Thus $f\in L_\gamma$.
Conversely, each $f\in L_\gamma$ maps to a locally trivial class by
the same local exactness.

Two elements of $L_\gamma$ map to the same class in $\Sha^1_B(M^\vee)$
if and only if their difference lies in $\im\delta=\Fp\gamma$. Hence
\[
  L_\gamma/\Fp\gamma\xrightarrow{\ \sim\ }\Sha^1_B(M^\vee).
\]
Under this isomorphism, taking the quotient gives
\eqref{rr:eq:Dgamma}.
\end{proof}

\subsection{Reducing the space \texorpdfstring{$D_\gamma$}{D-gamma}}

We next modify the first row of the defining system $\overline\rho$ so that,
for some finite set $B$ with $S_p\cup S_\infty\subseteq B\subseteq S$,
\[
  \im\!\left(H^2(G_{K,B},Z)\xrightarrow{i_*}H^2(G_{K,B},M)\right)
       \cap\Sha^2_B(M)=0.
\]
To use the description of $D_\gamma$ in \eqref{rr:eq:Dgamma}, we may
first need to enlarge $B$. Apply Lemma~\ref{rr:lem:initial-aux} with
$a=\chi_1$ and put $U=B\cup A_0\cup\{q_1\}$. Inflate the defining
system to $G_{K,U}$. By part~(iii) of that lemma,
$\Sha^1_U(\Fp)=\Sha^2_U(\Fp)=0$. By Lemma~\ref{rr:lem:relative-PT}
and \eqref{rr:eq:Dgamma} applied over $U$, it suffices to make
\[
  D_\gamma=\frac{L_\gamma}{\Fp\gamma+\Sha^1_U(W^\vee)}
\]
vanish, where
\[
  L_\gamma=\{f\in H^1(G_{K,U},W^\vee):
               f_v\in\Fp\gamma_v\text{ for every }v\in U\}.
\]
For fixed $U$ and $W$, this definition $D_\gamma$ applies to any class
$\gamma'\in H^1(G_{K,U},W^\vee)$. Since $H^1(G_{K,U},W^\vee)$ is
finite, $D_\gamma$ is finite-dimensional. Whenever $D_\gamma\ne0$,
we will choose $\gamma'$ with $\dim_{\Fp}D_{\gamma'}<\dim_{\Fp}D_\gamma$.
Induction on the dimension will then give the desired vanishing.

Recall that $\gamma(g)=-B_W(g)^{-T}r(g)^T$. We keep the action
$B_W(g)$ on $W$ fixed and vary the first row. To preserve
$a_{1,2}=\chi_1$, the new class must still satisfy
$\varepsilon_*(\gamma')=-\chi_1$. This is where we use the auxiliary
conditions in Lemma~\ref{rr:lem:initial-aux}(i) and~(ii). In particular,
the choice of $A_0$ in part~(i) uses $(\mathrm{D2})$.

\begin{lemma}\label{rr:lem:normalize}
For every $f\in L_\gamma$, there is a scalar $c\in\Fp$ such that
$\varepsilon_*(f-c\gamma)=0$.
\end{lemma}
\begin{proof}
The action on $M$ factors through $G_{K,B}$, so $\gamma$ is unramified
outside $B$. For each $q\in U\setminus B$, the class
$f_q\in\Fp\gamma_q$ is also unramified.  Thus $f$ descends to
$H^1(G_{K,B},W^\vee)$. Put $x=\varepsilon_*(f)\in H^1(G_{K,B},\Fp)$.
For $q\in A_0$, we have
\[
  x_q=\varepsilon_*(f_q)\in\Fp\varepsilon_*(\gamma_q)
      =\Fp\chi_{1,q}=0.
\]
By \eqref{rr:eq:detect-mod-a}, $x\in\Fp\chi_1$. Write $x=-c\chi_1$.
Since $\varepsilon_*(\gamma)=-\chi_1$, we obtain
$\varepsilon_*(f-c\gamma)=-c\chi_1+c\chi_1=0$.
\end{proof}

\begin{lemma}\label{rr:lem:descent}
If $D_\gamma\ne0$, there exist $f\in L_\gamma$ with
$\varepsilon_*(f)=0$ and $\lambda\in\Fp^\times$ such that
$\gamma'=\gamma-\lambda f$ satisfies
\[
  \varepsilon_*(\gamma')=-\chi_1,\qquad
  \dim_{\Fp}D_{\gamma'}<\dim_{\Fp}D_\gamma.
\]
\end{lemma}
\begin{proof}
Choose a nonzero class in $D_\gamma$. By Lemma~\ref{rr:lem:normalize},
we may choose a representative $f$ with $\varepsilon_*(f)=0$, since
subtracting a multiple of $\gamma$ preserves its class in $D_\gamma$.
There is a place $v_0\in U$ with $f_{v_0}\ne0$, for otherwise
$f\in\Sha^1_U(W^\vee)$. Since $f_{v_0}\in\Fp\gamma_{v_0}$, choose
$\lambda\in\Fp^\times$ such that $\gamma_{v_0}=\lambda f_{v_0}$.
Put $\gamma'=\gamma-\lambda f$. Then
\[
  \Fp\gamma'_v\subseteq\Fp\gamma_v\quad(v\in U),
  \qquad \gamma'_{v_0}=0.
\]
It follows that $L_{\gamma'}\subsetneq L_\gamma$, since $f_{v_0}\ne0$
excludes $f$ from $L_{\gamma'}$.

We have $\varepsilon_*(\gamma')=\varepsilon_*(\gamma)=-\chi_1$.
By Lemma~\ref{rr:lem:initial-aux}(ii), $\chi_{1,q_1}\ne0$, so both
$\gamma$ and $\gamma'$ are nonzero at $q_1$. Consequently,
\[
\begin{aligned}
  \dim_{\Fp}\bigl(\Fp\gamma+\Sha^1_U(W^\vee)\bigr)
    &=1+\dim_{\Fp}\Sha^1_U(W^\vee)\\
    &=\dim_{\Fp}\bigl(\Fp\gamma'+\Sha^1_U(W^\vee)\bigr).
\end{aligned}
\]
The denominators have the same dimension, while
$L_{\gamma'}\subsetneq L_\gamma$. Hence $\dim_{\Fp}D_{\gamma'}<\dim_{\Fp}D_\gamma$.
\end{proof}

\begin{lemma}\label{rr:lem:first-row}
Let $f\in L_\gamma$ satisfy $\varepsilon_*(f)=0$, and let
$\lambda\in\Fp^\times$. The change $\gamma\mapsto\gamma-\lambda f$
can be realized by changing the first row of $\rho_n$ while preserving
$a_{1,2}=\chi_1$. This gives a defining system $\overline\rho'$ over
$G_{K,U}$ for $(\chi_1,\ldots,\chi_n)$, and the new action on $M$ is
unramified outside $B$ and the action on $N/Z$ is preserved.
\end{lemma}
\begin{proof}
Dualizing the rows of \eqref{rr:eq:modules} gives the commutative diagram
\[
\begin{tikzcd}
0\arrow[r]&\Fp\arrow[r]\arrow[d,equal]&(N/Z)^\vee\arrow[r]\arrow[d,hook]
  &W^\vee\arrow[r]\arrow[d,hook,"\pi^\vee"]&0\\
0\arrow[r]&\Fp\arrow[r]&N^\vee\arrow[r]&M^\vee\arrow[r]&0.
\end{tikzcd}
\]
The connecting maps therefore fit into the commutative square
\[
\begin{tikzcd}[column sep=large]
H^1(G_{K,U},W^\vee)\arrow[r,"\delta_{(N/Z)^\vee}"]\arrow[d,"(\pi^\vee)_*"']
  &H^2(G_{K,U},\Fp)\arrow[d,equal]\\
H^1(G_{K,U},M^\vee)\arrow[r,"\delta_{N^\vee}"']
  &H^2(G_{K,U},\Fp).
\end{tikzcd}
\]
By the definition of $L_\gamma$ and local exactness,
$(\pi^\vee)_*(f)\in\Sha^1_U(M^\vee)$. Hence,  $\delta_{N^\vee}\circ (\pi^\vee)_*(f)
\in \Sha^2_U(\Fp)=0$. Thus $\delta_{(N/Z)^\vee}(f)=0$, and $f$
lifts to $H^1(G_{K,U},(N/Z)^\vee)$.

Write $j:W\hookrightarrow N/Z$ for the inclusion. Its dual $j^\vee$
drops the last coordinate. Choose a cocycle $\widetilde f$ representing
the lift of $f$. We may write them in coordinates as,
\[
  \widetilde f=(f_2,\ldots,f_{n-1},f_n)^T,\qquad
  f=(f_2,\ldots,f_{n-1})^T.
\]
The first coordinate $f_2=\varepsilon_*(f)=0$. 

The following short exact sequence
\[
\begin{tikzcd}
0\arrow[r]&(N/Z)^\vee\arrow[r]\arrow[d,two heads,"j^\vee"']
 &N^\vee\arrow[r]\arrow[d,two heads]&\Fp\arrow[r]\arrow[d,equal]&0\\
0\arrow[r]&W^\vee\arrow[r]&M^\vee\arrow[r]&\Fp\arrow[r]&0,
\end{tikzcd}
\]
induces the commutative square
\[
\begin{tikzcd}[column sep=large]
H^0(G_{K,U},\Fp)\arrow[r,"\delta_{N^\vee}"]\arrow[d,equal]
  & H^1(G_{K,U},(N/Z)^\vee)\arrow[d,"(j^\vee)_*"]\\
H^0(G_{K,U},\Fp)\arrow[r,"\delta_{M^\vee}"']
  & H^1(G_{K,U},W^\vee).
\end{tikzcd}
\]
Set $\widetilde\gamma=\delta_{N^\vee}(1)$. Then
$(j^\vee)_*(\widetilde\gamma)=\delta_{M^\vee}(1)=\gamma$.
Write the defining system in block form as
\[
  \overline\rho(g)=
  \begin{pmatrix}
    1&\widetilde r(g)&*\\
    0&B_{N/Z}(g)&w(g)\\
    0&0&1
  \end{pmatrix},
  \quad
  \begin{gathered}
    \widetilde r(g)\in\Fp^{1\times(n-1)},\qquad B_{N/Z}(g)\in U_{n-1},\\
    w(g)\in\Fp^{(n-1)\times1}.
  \end{gathered}
\]
The boundary cocycle is
$\widetilde\gamma(g)=-B_{N/Z}(g)^{-T}\widetilde r(g)^T$.
The modification $\widetilde\gamma\mapsto\widetilde\gamma-\lambda\widetilde f$
can therefore be written as
\[
  -B_{N/Z}(g)^{-T}\widetilde r(g)^T
  \longmapsto
  -B_{N/Z}(g)^{-T}\widetilde r(g)^T-\lambda\widetilde f(g).
\]
This corresponds to the row change
\[
  \widetilde r(g)\longmapsto\widetilde r'(g)
  =\widetilde r(g)+\lambda\widetilde f(g)^T B_{N/Z}(g).
\]
Since the first coordinate of $\widetilde f(g)$ is zero and
$B_{N/Z}(g)$ is upper triangular, the first coordinate of
$\lambda\widetilde f(g)^T B_{N/Z}(g)$ is zero. Hence
$\widetilde r'(g)$ has the same first coordinate as $\widetilde r(g)$,
so the row change preserves $a_{1,2}=\chi_1$.
 Thus
\[
  \overline\rho'(g)=
  \begin{pmatrix}
    1&\widetilde r'(g)&*\\
    0&B_{N/Z}(g)&w(g)\\
    0&0&1
  \end{pmatrix}
\]
is a defining system for $(\chi_1,\ldots,\chi_n)$.

Finally, the upper-left $(n-1)\times(n-1)$ block determines the action
on $M$. For $v\notin B$, the restriction of $f$ to inertia $I_v$ is
zero, as in the proof of Lemma~\ref{rr:lem:normalize}. Thus for $g\in I_v$
we have $\widetilde f(g)=(0,\ldots,0,f_n(g))^T$. Since $B_{N/Z}(g)$
is upper unitriangular, the correction to $\widetilde r(g)$ is adding
$(0,\ldots,0,\lambda f_n(g))$. Only the last entry of the row can
change on inertia. This entry lies outside the block acting on $M$,
so the new action on $M$ remains unramified outside $B$.
\end{proof}

\begin{proposition}
\label{rr:prop:prepared}
After finitely many first-row modifications over $G_{K,U}$, one can modify
the defining system such that  the map
$\Sha^1_U(W^\vee)\to\Sha^1_U(M^\vee)$ is surjective. In particular,
\begin{equation}\label{rr:eq:prepared}
\im\bigl(H^2(G_{K,U},Z)\to H^2(G_{K,U},M)\bigr)
\cap\Sha^2_U(M)=0.
\end{equation}
\end{proposition}
\begin{proof}
Whenever $D_\gamma\ne0$, Lemmas~\ref{rr:lem:descent} and~\ref{rr:lem:first-row}
give a first-row modification that lowers $\dim D_\gamma$. It preserves
$\chi_1$ and keeps $M$ unramified outside $B$, so we can iterate with the
same $A_0$ and $q_1$. After finitely many steps $D_\gamma=0$, giving
surjectivity by \eqref{rr:eq:Dgamma}. Lemma~\ref{rr:lem:relative-PT}
with $B=U$ then gives \eqref{rr:eq:prepared}.
\end{proof}

\section{Completing the last column}

To complete the proof, we establish the analogue of
Proposition~\ref{prop:locally-zero-xi}. As in Part~I, we modify the
entry $a_{1,n}$ of the defining system $\overline\rho$ by a character
$t$ so that $\xi_t$ is locally trivial everywhere. To choose $t$, we
use Lemma~\ref{rr:lem:scalar-approx}, the analogue of
Lemma~\ref{lem:approximation}. This may require enlarging $U$ to a
finite set $U'\subseteq S$, with $t\in H^1(G_{K,U'},\Fp)$.
The following lemmas show that the two properties we need persist as
we adjoin the auxiliary primes one at a time.

\begin{lemma}\label{rr:lem:persistence}
Suppose $\Sha^1_U(\Fp)=0$ and the map
$\Sha^1_U(W^\vee)\to\Sha^1_U(M^\vee)$ is surjective.
Let $q\in S\setminus U$ be a finite place with $\chi_{1,q}\ne0$, and
put $U'=U\cup\{q\}$. Then $\Sha^1_{U'}(\Fp)=0$ and the map
\[
  \Sha^1_{U'}(W^\vee)\longrightarrow\Sha^1_{U'}(M^\vee)
\]
is surjective.
\end{lemma}
\begin{proof}
  $\Sha^1_{U'}(\Fp)=0$ follows from the injection
$\Sha^1_{U'}(\Fp)\hookrightarrow\Sha^1_U(\Fp)=0$ 
by  Lemma~\ref{rr:lem:sha-descent}.

Let $b'\in\Sha^1_{U'}(M^\vee)$. By Lemma~\ref{rr:lem:sha-descent},
$b'$ is the inflation of a class $b\in\Sha^1_U(M^\vee)$. By the
assumed surjectivity over $U$, choose $f\in\Sha^1_U(W^\vee)$ mapping
to $b$. Its inflation $f'$ maps to $b'$ and is locally trivial at
every place in $U$. It remains to show that $f'_q=0$.

Since $b'_q=0$, local exactness of \eqref{rr:eq:dual-sequence} gives
$f'_q\in\im\delta_q=\Fp\gamma_q$, where $\gamma_q=\delta_q(1)$.
Write $f'_q=\lambda\gamma_q$. Because $f$ is locally trivial on $U$,
its first-coordinate character $\varepsilon_*(f)$ belongs to
$\Sha^1_U(\Fp)=0$. Inflating and localizing at $q$, we obtain
\[
  0=\varepsilon_*(f'_q)=\lambda\varepsilon_*(\gamma_q)
    =-\lambda\chi_{1,q}
\]
by \eqref{rr:eq:pi-gamma}. Since $\chi_{1,q}\ne0$, we have
$\lambda=0$ and hence $f'_q=0$. Thus $f'\in\Sha^1_{U'}(W^\vee)$
is a lift of $b'$.

\end{proof}

Apply Lemma~\ref{rr:lem:scalar-approx} with $T=U$ and $a=\chi_1$.
It supplies a finite set $A'\subseteq S\setminus U$ with
$\chi_{1,q}\ne0$ at every $q\in A'$. Put $U'=U\cup A'$, we have 
\begin{equation}
H^1(G_{K,U'},\Fp)\longrightarrow
\prod_{v\in U}H^1(K_v,\Fp)
\end{equation}
is surjective. View the defining system over $G_{K,U'}$ by inflation from $G_{K,U}$. For
$t\in H^1(G_{K,U'},\Fp)$, change the entry similarly as \eqref{eq:far-row-twist} in Part~I by
\[
a_{1,n}\to a_{1,n}+t.\]

This changes the action on $N$ to that on
$N_t$ and preserves the actions on $M$ and $N/Z$. Similarly as \eqref{eq:xi-t}, we have
\begin{equation}\label{rr:eq:Et}
 \xi_t=\delta_{N_t}(\chi_n)=i_*(\beta+t\cup\chi_n)
 \quad\text{in }H^2(G_{K,U'},M).
\end{equation}
By Lemma \ref{lem:obs in part2}, out goal is to show that $\xi_t=0$ for some $t$.

\begin{lemma}\label{rr:lem:locally-zero-xi}
There is a character $t\in H^1(G_{K,U'},\Fp)$ such that $\xi_t$ in
\eqref{rr:eq:Et} is locally zero at every place of $K$.
\end{lemma}
\begin{proof}
As in Proposition~\ref{prop:locally-zero-xi}, we first prescribe
$t_v\in H^1(K_v,\Fp)$ for each $v\in U$.
\begin{itemize}
\item If $\chi_{1,v}\ne0$, take $t_v=0$.
By Lemma~\ref{lem:local-scalar-image}, the map
$i_*:H^2(K_v,Z)\to H^2(K_v,M)$ in \eqref{rr:eq:Et} is zero.
\item If $\chi_{1,v}=0$ and $\chi_{n,v}=0$, take $t_v=0$.
Then $\delta_N(\chi_{n,v})=0$.
\item If $\chi_{1,v}=0$ and $\chi_{n,v}\ne0$, use the identification
$Z\simeq\Fp\simeq\mu_p$. By local Tate duality, the map
$u\mapsto u\cup\chi_{n,v}$ is surjective onto $H^2(K_v,Z)$.
Choose $t_v$ such that $\beta_v+t_v\cup\chi_{n,v}=0$.
\end{itemize}
By the choice of $U'$ in Lemma~\ref{rr:lem:scalar-approx}, there is a
character $t\in H^1(G_{K,U'},\Fp)$ with these localizations.
Thus \eqref{rr:eq:Et} gives $\xi_{t,v}=0$ for every $v\in U$.
At each $q\in U'\setminus U$ we have $\chi_{1,q}\ne0$, so
Lemma~\ref{lem:local-scalar-image} again gives $\xi_{t,q}=0$,
regardless of $t_q$. Finally, at every $v\notin U'$ the class $\xi_t$
is unramified, so its localization vanishes by Lemma~\ref{lem:um vanish}.
\end{proof}

\begin{proof}[Proof of Theorem~\ref{rr:overview:thm:main}]
Choose a defining system for $\chi_1,\ldots,\chi_n$ over $G_{K,S}$.
If some $\chi_j=0$, the result follows from analogous block argument of 
Lemma~\ref{lem:zero-entry}.
Otherwise, choose $U\subseteq S$ as in Lemma~\ref{rr:lem:initial-aux}
with $a=\chi_1$, so that $\Sha^1_U(\Fp)=0$. By
Proposition~\ref{rr:prop:prepared}, we may choose the defining system
over $G_{K,U}$ so that $\Sha^1_U(W^\vee)\to\Sha^1_U(M^\vee)$ is surjective.

Let $U'$ and $t$ be as in Lemma~\ref{rr:lem:locally-zero-xi}.
Since $\chi_{1,q}\ne0$ for every $q\in U'\setminus U$, successive
applications of Lemma~\ref{rr:lem:persistence} give the same
surjectivity over $U'$. Thus, by \eqref{rr:eq:Et}, the local
vanishing of $\xi_t$, and Lemma~\ref{rr:lem:relative-PT} with $B=U'$, we have
\[
  \xi_t\in
  \im\!\left(H^2(G_{K,U'},Z)\xrightarrow{i_*}H^2(G_{K,U'},M)\right)
  \cap\Sha^2_{U'}(M)=0.
\]
Lemma~\ref{lem:obs in part2} applied to the modified defining system
gives $0\in\ang{\chi_1,\ldots,\chi_n}$ over $G_{K,U'}$.
Inflating this defining system along $G_{K,S}\twoheadrightarrow G_{K,U'}$
gives the same conclusion over $G_{K,S}$.
\end{proof}

\begin{corollary}\label{rr:cor:frob}
Under \eqref{rr:eq:standing}, If $S$ satisfies condition 
$(\mathrm{Frob}_p)$, then $G_{K,S}$ has Massey
Massey vanishing property.
\end{corollary}

\begin{proof}[Proof of Theorem~\ref{rr:overview:thm:density} and
Corollary~\ref{rr:cor:frob}]
Under the density bound \eqref{rr:overview:eq:delta},
Lemma~\ref{rr:lem:densities} shows that $S$ satisfies conditions
$(\mathrm{D1})$ and $(\mathrm{D2})$. If $S$ satisfies condition $(\mathrm{Frob}_p)$,
the same two conditions follow from Lemma~\ref{rr:lem:frob-implies-detection}.
In either case, Theorem~\ref{rr:overview:thm:main} gives the Massey
vanishing property for $G_{K,S}$ in every length $n\geq3$.
\end{proof}

If we control the size of the finite set of primes when we enlarge them at each step,
the method of the proof in fact gives a stronger result, which we state as a separate theorem.

\begin{theorem}\label{rr:thm:uniform}
Assume \eqref{rr:eq:standing} and suppose that $S$ satisfies
$(\mathrm{D1})$ and $(\mathrm{D2})$. For every finite set $B$ with
$S_p\cup S_\infty\subseteq B\subseteq S$, there is a finite set $B'$
with $B\subseteq B'\subseteq S$ such that the following holds for every
$n\geq3$. If $\chi_1,\ldots,\chi_n\in H^1(G_{K,B},\Fp)$ and
$\ang{\chi_1,\ldots,\chi_n}$ is defined over $G_{K,B}$, then
\[
  0\in\ang{\inf\chi_1,\ldots,\inf\chi_n}
  \quad\text{over }G_{K,B'},
\]
where $\inf$ denotes inflation along $G_{K,B'}\twoheadrightarrow G_{K,B}$.

For each $a\in H^1(G_{K,B},\Fp)$, there is a finite set $U'_a$ with
$B\subseteq U'_a\subseteq S$ and
\[
  |U'_a\setminus B|\leq 3d,\qquad d=\dim_{\Fp}H^1(G_{K,B},\Fp),
\]
such that the same conclusion holds over $G_{K,U'_a}$ for every
$n\geq3$ and every such tuple with $\chi_1=a$.
\end{theorem}

\begin{proof}
Fix $a\ne0$. In Lemma~\ref{rr:lem:initial-aux}, we need not choose a
prime for every $x\notin\Fp a$. It suffices to choose one prime at a
time that lowers the dimension of the localization kernel until the
kernel equals $\Fp a$. Thus we may take $|A_0|\leq d-1$. Adjoining
$q_1$ gives $U_a=B\cup A_0\cup\{q_1\}$ with $|U_a\setminus B|\leq d$.

Since each added prime lies outside $S_p$, restriction to tame inertia
shows that allowing ramification there increases the dimension of the
space of mod-$p$ characters by at most one. Hence
\[
  \dim_{\Fp}H^1(G_{K,U_a},\Fp)\leq 2d.
\]

In Lemma~\ref{rr:lem:scalar-approx}, the same argument of lowering the
kernel dimension one prime at a time gives $|A'|\leq 2d$. Thus
$U'_a=U_a\cup A'$ satisfies
\[
  |U'_a\setminus B|\leq d+2d=3d.
\]

The proof of Theorem~\ref{rr:overview:thm:main} works over this $U'_a$
for every length with first entry $a$. Taking $U'_0=B$ by
Lemma~\ref{lem:zero-entry}, we obtain the common finite set
$B'=\bigcup_{a\in H^1(G_{K,B},\Fp)}U'_a$ by inflation.
\end{proof}

\section{Small-density sets with Massey vanishing}

The density bound of Theorem~\ref{rr:overview:thm:density} ensures that $S$ meets
both $(\mathrm{D1})$ and $(\mathrm{D2})$ . Much smaller
sets can meet the same conditions.

\begin{proposition}
\label{rr:prop:small}
Let $K(p)$ be the maximal pro-$p$ extension of $K$. For a finite
Galois extension $L/K$, let $\cs(L/K)$ denote the set of finite places
of $K$ that split completely in $L$. Suppose that
\begin{equation}\label{rr:eq:disjoint}
  L\cap K(p)=K.
\end{equation}
This holds, in particular, if $p\nmid [L:K]$.
Then $\cs(L/K)$ satisfies $(\mathrm{Frob}_p)$ and has Dirichlet
density $1/[L:K]$. Consequently, if $\mu_p\subseteq K$ and
$S_p\cup S_\infty\cup\cs(L/K)\subseteq S$, then $G_{K,S}$ has the
Massey vanishing property for every length $n\geq 3$.
\end{proposition}
\begin{proof}
Every finite subextension of $K(p)/K$ has $p$-power degree. Thus
$[L\cap K(p):K]$ is a power of $p$ dividing $[L:K]$. Hence
\eqref{rr:eq:disjoint} holds when $p\nmid [L:K]$.

Let $F/K$ be a finite Galois $p$-extension and let $C$ be a conjugacy
class in $\Gal(F/K)$. Since $F\subseteq K(p)$, hypothesis
\eqref{rr:eq:disjoint} gives $L\cap F=K$. Both extensions are Galois,
so restriction to $L$ and $F$ gives an isomorphism
\[
  \Gal(LF/K)\xrightarrow{\sim}\Gal(L/K)\times\Gal(F/K).
\]
By the Chebotarev density theorem, infinitely many finite places $v$
of $K$ are unramified in $LF$ and have Frobenius class $\{1\}\times C$
under this isomorphism. The first coordinate says that $v$ splits
completely in $L$, and the second coordinate gives $\Frob_v(F/K)\in C$.
Thus $\cs(L/K)$ satisfies $(\mathrm{Frob}_p)$.

The places in $\cs(L/K)$ are precisely the unramified places with
trivial Frobenius in $\Gal(L/K)$. Applying Chebotarev to the identity
class gives $\delta(\cs(L/K))=1/[L:K]$. Any $S$ containing
$\cs(L/K)$ also satisfies $(\mathrm{Frob}_p)$, so under the stated
hypotheses Corollary~\ref{rr:cor:frob} gives the Massey vanishing
property for $G_{K,S}$.
\end{proof}

\begin{proposition}\label{rr:prop:zero}
For every number field $K$ and prime $p$, there exists a set $S_0$ of
finite places such that the Dirichlet density $\delta(S_0)=0$,
and $S_0$ satisfies $(\mathrm{Frob}_p)$.  
One may adjoin any prescribed finite collection of places without changing these properties.
\end{proposition}
\begin{proof}
  There are countably many finite Galois $p$-extensions of $F/K$, 
and each $\Gal(F/K)$ has only finitely many
conjugacy classes $C$. Hence, the set of pairs $\{(F,C)\}$ is countable.
List these pairs without repetition as $P_1,P_2,\cdots$. To form a new
sequence, write down the first pair, then the first two pairs, then the
first three pairs, and so on.
\[
  P_1 \;\big|\; P_1,P_2 \;\big|\; P_1,P_2,P_3
      \;\big|\; P_1,P_2,P_3,P_4 \;\big|\; \cdots .
\]
Denote the $j$th term of the new sequence by $(F_j,C_j)$. Each pair $P_k$
occurs infinitely often in the new sequence $(F_j,C_j)$.

Write $Nv$ for the size of the residue field at $v$. We choose the prime
in the set $S_0$ by induction on $j$. 
At step $j$,the
Chebotarev density theorem gives infinitely many finite places $v$
unramified in $F_j$ with $\Frob_v(F_j/K)\in C_j$. Only finitely many
places of $K$ have norm at most $2^j$, so we can choose such a place
$v_j$ with $Nv_j>2^j$, distinct from $v_1,\ldots,v_{j-1}$.
Put $S_0=\{v_j:j\ge1\}$. For each fixed pair $(F,C)$, its infinitely
many occurrences in the sequence give distinct places in $S_0$ with
Frobenius in $C$. Thus $S_0$ satisfies $(\mathrm{Frob}_p)$.

The norm bound gives, for every real $s>1$,
\[
  \sum_{v\in S_0}(Nv)^{-s}
  \leq \sum_{j\ge1}(Nv_j)^{-1}
  \leq \sum_{j\ge1}2^{-j}=1.
\]
By definition, the Dirichlet density of $S_0$ is
\[
  \delta(S_0):=\lim_{s\to1^+}
  \frac{\displaystyle\sum_{v\in S_0}(Nv)^{-s}}{\log(1/(s-1))}
\]
whenever this limit exists. The numerator lies between $0$ and $1$ by
the preceding estimate, while the denominator tends to $+\infty$.
Hence the limit exists and $\delta(S_0)=0$.
\end{proof}

\begin{corollary}
If $\mu_p\subseteq K$, there exists a set $S$ of Dirichlet density zero,
containing $S_p\cup S_\infty$ and any prescribed finite set of places,
such that $G_{K,S}$ satisfies  Massey vanishing property.
\end{corollary}
\begin{proof}
For the prescribed finite set $T$, take $S=S_0\cup S_p\cup S_\infty\cup T$ and apply
Proposition~\ref{rr:prop:zero} and Corollary~\ref{rr:cor:frob}.
\end{proof}

\begin{remark}
  In the Proposition~\ref{rr:prop:zero},
the primes in set $S_0$ can be chosen to be arbitrarily sparse
by replacing the bound $Nv_j>2^j$ with $Nv_j>2^{j^n}$ for any $n>0$. 
\end{remark}

\bibliographystyle{amsalpha}
\bibliography{references}
\end{document}